\documentclass[a4wide,12pt, leqno]{amsart}
\usepackage{latexsym,amssymb,amsthm,amsmath}
\usepackage[mathscr]{eucal}
\usepackage{color,graphicx,array, amscd}
\usepackage{a4wide}

\usepackage{enumitem}
\IfFileExists{stmaryrd.sty}{\usepackage{stmaryrd}}{}
\providecommand{\owedge}{\mathbin{\mathpalette\owedgefallback\relax}}
\newcommand{\owedgefallback}[2]{\ooalign{\hfil$#1\circ$\hfil\cr\hfil$#1\wedge$\hfil\cr}}
\theoremstyle{plain}

\newtheorem{theorem}{Theorem}
\newtheorem{lemma}[theorem]{Lemma}
\newtheorem{proposition}[theorem]{Proposition}
\newtheorem{corollary}[theorem]{Corollary}
\newtheorem{definition}[theorem]{Definition}

\newtheorem{example}[theorem]{Example}
\newtheorem{problem}[theorem]{Problem}

\theoremstyle{remark}

\newtheorem{remark}{Remark}

\def\Vec#1{\mbox{\boldmath $#1$}}

\newcommand{\nag}{\nabla^g}
\newcommand{\Rc}{\mathcal R}
\newcommand{\perpn}{{}^{\perp}\!\nabla}
\newcommand{\Ric}{\mathrm{Ric}}
\newcommand{\Id}{\mathrm{Id}}

\title{The Axiom of planes and spheres on statistical manifolds} 
\author{Jun-ichi Inoguchi}
\address[J.~I.]{Department of Mathematics, Hokkaido University, 
Sapporo, {\rm 060-0810}, Japan}
\email{inoguchi@math.sci.hokudai.ac.jp}
\thanks{The first named author is partially supported by JSPS 
 KAKENHI Grant Number JP23K03081.}

\author{Shimpei Kobayashi}
\address[S.-P.~K.]{Department of Mathematics, Hokkaido University, 
Sapporo, {\rm 060-0810}, Japan}
\email{shimpei@math.sci.hokudai.ac.jp}
\thanks{The second named author is partially supported by JSPS 
KAKENHI Grant Number JP22K03304.}

\author[K.~Takano]{Kazuhiko Takano}
\address[T.~K.]{Department of Mathematics, Institute of Humanities, Shinshu University, Matsumoto, 
390--8621, Japan}
\email{ktakano@shinshu-u.ac.jp}


\begin{document}

\begin{abstract}
The axiom of planes is a classical characterization of Riemannian manifolds 
of constant sectional curvature. 
In this paper, we extend this notion to statistical manifolds. 
We prove a rigidity theorem: any statistical manifold of dimension $n \geq 3$ 
satisfying the axiom of planes is necessarily a 
Riemannian manifold of 
constant sectional curvature. 
On the other hand, any statistical manifold of dimension $n \geq 3$ 
satisfying the axiom of spheres is necessarily a 
statistical manifold of 
constant curvature and locally 
conformally-projectively equivalent to a flat Riemannian manifold 
with trivial statistical structure.
\end{abstract}
\maketitle


\section*{Introduction}

This article addresses the naive question: \emph{what is a space form in statistical manifold theory?}

\smallskip

As is well known, in Riemannian geometry, spaces of constant curvature are characterized as
Riemannian manifolds satisfying the axiom of
\emph{free mobility}
(Helmholtz \cite{Helmholtz}).
According to Cartan \cite{Cartan27,Cartan}, a
Riemannian $n$-manifold $(M,g)$ is said to satisfy the
\emph{axiom of $r$-planes} if for each point $p \in M$
and any $r$-dimensional linear subspace $\Pi$ of
the tangent space $T_{p}M$, there exists an $r$-dimensional
totally geodesic submanifold $N$ of $M$ containing $p$
such that the tangent space of $N$ at $p$ coincides with $\Pi$,
where $r$ is a fixed integer so that $2 \leq r < n$.
Note that Riemann \cite{Riemann} mentioned the axiom of $2$-planes 
in postulating the existence of a surface $\varSigma$ passing through 
three given points with the property that every straight line having 
two points in $\varSigma$ is completely contained in $\varSigma$.

Beltrami \cite{Beltrami} proved that a Riemannian $n$-manifold of
constant curvature satisfies the axiom of $2$-planes,
and the converse statement was proved by Schur \cite{Schur}.
The result due to Schur was also obtained by
Schl{\"a}fli \cite{Schlaefli}
in combination with the work by Klein \cite{Klein} (see \cite{Cartan55}).

Cartan \cite{Cartan} later generalized these results, proving
that a Riemannian manifold $(M,g)$ of dimension $n > 2$
is of constant curvature if and only if it satisfies
the axiom of $r$-planes for some $r$.

\smallskip

On the other hand, Leung and Nomizu \cite{LN} introduced the
\emph{axiom of $r$-spheres}.
A Riemannian manifold $(M,g)$ satisfies the
axiom of $r$-spheres if for each point $p \in M$
and any $r$-dimensional subspace $\Pi\subset T_{p}M$,
there exists an $r$-dimensional
extrinsic sphere (a totally umbilical submanifold $N$
with a parallel mean curvature vector field) such that
$T_{p}N=\Pi$. They proved that a
Riemannian manifold of dimension $n>2$
is of constant curvature if and only if
it satisfies the axiom of $r$-spheres
for some $r$~($2\leq r<n$).
Note that the case $r = n-1$ was originally proved by
Schouten \cite[p.~180]{Schouten}
(see also Kowalski \cite{Kowalski}).
Leung and Nomizu pointed out that if we weaken
the axiom of spheres by relaxing the condition from an extrinsic sphere to a
totally umbilic submanifold,
then $(M,g)$ is conformally flat.
See Schouten \cite{Schouten2},
Stellmacher \cite{Stellmacher}, and
Yano and Muto \cite{YaMu}. The axiom of spheres is sometimes used 
to prove the constancy of sectional curvatures, see \textit{e.g.}, \cite{ALS,AL}.

\smallskip

Now let us turn our attention to the setting of statistical manifolds.
A Riemannian manifold $(M,g)$ equipped with a torsion free linear connection $\nabla$
is said to be a \emph{statistical manifold} if the $(0,3)$-tensor field
$C=\nabla g$ is totally symmetric \cite{Kurose90}. The tensor field $C$ is called the \emph{cubic form} or
the \emph{skewness} (in the sense of Lauritzen \cite{Lauritzen}).
A statistical manifold $(M,g,\nabla)$ is equivalently characterized by
the triplet $(M,g,C)$, which follows the original definition provided by Lauritzen.
In the case where $C=0$, the statistical manifold reduces to a
Riemannian manifold with the Levi-Civita connection $\nabla^g$. 
A statistical manifold $(M,g,\nabla)$ is said to be 
of \emph{constant curvature} $k$ if 
the curvature tensor field $R$ has the form:
\[
R(X,Y)Z=k\{g(Y,Z)X-g(Z,X)Y\}.
\]
Here $k$ is a constant.

\smallskip

Vos \cite{Vos} developed the geometry of statistical submanifolds and derived the corresponding Gauss--Codazzi--Ricci equations. This framework provides a natural setting in which to ask how the existence of distinguished submanifolds constrains the ambient statistical structure.

\smallskip

One of the motivations of this work is to examine whether the development of 
submanifold theory in statistical geometry can reveal geometric phenomena 
that are intrinsic to the statistical structure, 
rather than merely reproduce familiar Riemannian notions under additional compatibility conditions. 
In particular, we investigate how the geometric conditions imposed on submanifolds constrain the cubic form, 
and whether nontrivial statistical structures can survive under these constraints.

\smallskip

In this article, we introduce the axiom of planes and the axiom
of spheres to the theory of statistical manifolds.

First, concerning on the axiom of planes, 
our investigation reveals a remarkable rigidity:
the abundance of such ``planes" forces the underlying
statistical structure to collapse into a classical Riemannian one.

\begin{theorem}\label{thm:Main1}
Let $(M,g,\nabla)$ be a statistical manifold of dimension $n > 2$.
If $(M,g,\nabla)$ satisfies the axiom of $r$-planes for some $r$~$(2\leq r<n)$, then
$C = 0$ and $(M,g)$ is a space of constant curvature. 

Conversely, every Riemannian manifold $(M,g,\nabla^g)$ of constant curvature 
equipped with trivial cubic form $C=0$ satisfies the axiom of planes for any $r$~$(2\leq r<n)$.
\end{theorem}

This result suggests that the existence of a \emph{rich} family of
totally geodesic submanifolds is incompatible with the presence of a non-trivial cubic form $C$.

On the other hand, 
the axiom of spheres characterizes 
statistical manifolds of specific type.
To describe our theorem, here we introduce the 
following notion. 

A statistical manifold $(M,g,\nabla)$ of dimension $n\geq3$ is called a
\emph{statistical space form of constant curvature $k$} in this paper if it satisfies the following conditions:
\begin{enumerate}
\item[(S1)] There exists a concircular vector field $W$, that is, for some smooth function $\lambda$,
\[
\nabla^g W=\lambda\,\mathrm{Id}.
\]
\item[(S2)] The skewness operator $K=2(\nabla^g-\nabla)$ has the form
\[
K(X)Y=\omega(X)Y+\omega(Y)X+g(X,Y)W,
\qquad \omega=g(W,\cdot).
\]
\item[(S3)] With $G(X,Y)Z=g(Y,Z)X-g(X,Z)Y$, the curvature tensor $R$ of $\nabla$ satisfies, for a constant $k$,
\[
R=kG.
\]
\end{enumerate}

In fact, (S1) follows from (S2) and (S3), as proved in Corollary~\ref{lem:special-K}. We include it explicitly to highlight the underlying geometry. Thus the structures considered here are precisely the constant-curvature statistical manifolds with divisible cubic form; we use the term \emph{statistical space form} as a concise name for this class. Explicitly, the cubic form satisfies
\[
C(X,Y,Z)=\omega(X)g(Y,Z)+\omega(Y)g(X,Z)+\omega(Z)g(X,Y).
\]
The one-form $\omega$, and hence $W$, is uniquely determined by $C$, since
\[
\operatorname{tr}_g C(X,\cdot,\cdot)=(n+2)\omega(X).
\]
In particular, the statistical connection is explicitly given by
\[
\nabla_XY=\nabla^g_XY-\frac12\bigl\{
\omega(X)Y+\omega(Y)X+g(X,Y)W\bigr\}.
\]
When $W\equiv0$, this reduces to a classical Riemannian space form. In general, however, (S3) concerns the curvature of $\nabla$ and does not require $g$ to have constant sectional curvature. The following theorem characterizes this class by the axiom of spheres.

\begin{theorem}\label{thm:Main2}
Let $(M,g,\nabla)$ be a statistical manifold of dimension $n>2$.
If $(M,g,\nabla)$ satisfies the axiom of $r$-spheres for some $r$~$(2\leq r<n)$, then
$(M,g,\nabla)$ is a statistical space form. Moreover 
it is  locally 
conformally-projectively equivalent to a flat Riemannian manifold 
with trivial cubic form.

Conversely, every statistical space form satisfies the axiom of spheres for any $r$~$(2\leq r<n)$.
\end{theorem}

More explicitly, the local normal form established in Theorem~\ref{thm:B} shows that, wherever $W\neq0$, these structures can be written as
\[
 g=dt^2+\varphi(t)^2\hat g_c,\qquad
 W=\varphi(t)\partial_t,\qquad \omega=\varphi(t)\,dt,
\]
where $\hat g_c$ is an $(n-1)$-dimensional metric of constant sectional curvature $c$, and
\[
 \ddot\varphi=-k\varphi+\tfrac12\varphi^3,
 \qquad
 \dot\varphi^2=\tfrac14\varphi^4-k\varphi^2+c.
\]
The metric is therefore obtained by scaling a fixed space form along one transverse variable, while the connection is given by the explicit formula above. Conversely, these data define a statistical space form on any interval where $\varphi\neq0$. For a simple non-Riemannian example, take the product metric on $\mathbb R\times\mathbb S^{n-1}(\rho)$ and $W=(2/\rho)\partial_t$. The resulting statistical connection has constant curvature $k=2/\rho^2$, although $g$ has mixed sectional curvature $0$ and sectional curvature $1/\rho^2$ in the sphere directions; see Example~\ref{ex:cyl}.

\bigskip

\noindent
\emph{Conventions}
\begin{itemize}
\item All manifolds are assumed to be connected unless otherwise stated.
\item Let $(M,g)$ be a Riemannian manifold with 
Levi-Civita connection $\nabla^g$, the Riemannian curvature $R^g$ is 
defined by
\[
R^g(X,Y)=[\nabla^g_X,\nabla^g_Y]-\nabla^g_{[X,Y]}.
\]
The sectional curvature of the plane section $X\wedge Y$ is denoted by
$\mathrm{sec}^g(X\wedge Y)$.
\item The space of smooth sections of a vector bundle $E$ is denoted by 
$\varGamma(E)$.
\end{itemize}

\section{Preliminaries}
\subsection{The second fundamental forms of smooth maps}
Let $M=(M,\nabla)$ be an $n$-manifold 
equipped with a linear connection $\nabla$. 
For a smooth map $f:N\to M$ 
of an $r$-manifold $N$, we take the 
pull-backed bundle 
\[
f^{*}TM=\bigcup_{p\in N}T_{f(p)}M,
\]  
where $TM$ is the tangent bundle of $M$. 
The differential $df$ is 
interpreted as an $f^{*}TM$-valued 
$1$-form on $N$.

The linear connection $\nabla$ 
induces a unique 
linear connection $\nabla^{f}$  
on $f^{*}TM$ satisfying 
\[
\nabla^{f}_{X}(V\circ f)=
(\nabla_{f_{*}X}V)\circ f,
\quad V\in\varGamma(TM).
\]
The connection $\nabla^{f}$ is 
called the \emph{induced connection}. 

The \emph{exterior covariant derivative} 
$d^{\nabla^{f}}df$ 
of $df$ is computed as
\[
d^{\nabla^{f}}df(X,Y)=
\nabla^{f}_{X}df(Y)
-\nabla^{f}_{Y}df(X)-df([X,Y])
=(f^{*}T)(X,Y),
\]
where $T$ is the torsion tensor field 
of $\nabla$. Thus $df$ is a closed 
$f^{*}TM$-valued $1$-form if and only if 
$f^{*}T=0$.

In case, a linear connection ${}^N\nabla$ on $N$ is 
prescribed, then 
the \emph{second fundamental form} 
$\nabla df$ of a smooth map 
$f:(N,{}^N\nabla)\to 
(M,\nabla)$ (with respect to $({}^N\nabla,\nabla)$)is defined by
\[
(\nabla{d}f)(Y;X)
=(\nabla_{X}df)Y
=\nabla^{f}_{X}f_{*}Y-
df({}^{N}\nabla_XY),
\quad X,Y\in\varGamma(TN).
\] 
If ${}^N\nabla$ is torsion free, then $\nabla df$ is symmetric if and only if $f^*T=0$. In general, writing $T^N$ for the torsion of ${}^N\nabla$, one has
\[
(\nabla df)(Y;X)-(\nabla df)(X;Y)
=T(dfX,dfY)-df(T^N(X,Y)).
\]

\subsection{Conformal geometry of Riemannian manifolds}
Let $(M,g)$ be a Riemannian manifold. 
A diffeomorphism $f$ on $M$ is said to be a 
\emph{conformal transformation} if 
it satisfies $f^{*}g=e^{2u}g$ for some 
smooth function $u$. 
In particular, $(M,g)$ is said to be 
\emph{conformally flat} if 
there exists a smooth function 
$u$ such that $e^{2u}g$ is a flat metric. 
A vector field $V$ is said to be 
a \emph{conformal vector field} if its 
local flows are local conformal transformation, 
\textit{i.e.}, $\pounds_{V}g=2\lambda g$ for some smooth function 
$\lambda$.

For any smooth function $u$ on $M$, 
the Riemannian metric $g^{\prime}=e^{2u}g$ is 
called a \emph{conformal change} of $g$. 
The Levi-Civita connections of $g^{\prime}$ and 
$g$ are related by
\begin{equation}\label{eq:WC}
\nabla^{g^{\prime}}_{X}Y
=\nabla^{g}_{X}Y+du(X)Y+du(Y)X-g(X,Y)\mathrm{grad}_{g}u.
\end{equation}

For any symmetric tensor field $S$ of type $(0,2)$ 
on $(M,g)$, we define 
\[
\mathcal{R}(S)(X,Y)Z=S(Y,Z)X-S(Z,X)Y+g(Y,Z)S^{\#}X-g(Z,X)S^{\#}Y.
\]
where 
\[
S(X,Y)=g(S^{\#}X,Y).
\]
In particular, 
\[
\mathcal{R}(g)=2G.
\]
Next, for any curvature-like tensor 
field $L$, its \emph{Ricci tensor field}  is 
defined 
\[
\mathrm{Ric}(L)(X,Y)=\mathrm{tr}(Z\longmapsto L(Z,X)Y).
\]
The \emph{scalar curvature} of $L$ is $\rho(L)=\mathrm{tr}_{g}\mathrm{Ric}(L)$. 
The Ricci tensor field and the scalar curvature of the Riemannian curvature $R^g$ are denoted by
$\mathrm{Ric}^g$ and $\rho^{g}$, respectively.

\begin{remark}
{\rm For any symmetric 
tensor fields $S_1$ and $S_2$ of type $(0,2)$,
the \emph{Kulkarni-Nomizu product}
$S_1\owedge S_2$ is defined by
\begin{align*}
(S_1\owedge S_2)(X,Y,Z,W)
=&\,S_{1}(X,Z)S_{2}(Y,W)
+S_{1}(Y,W)S_{2}(X,Z)
\\
& -S_{1}(X,W)S_{2}(Y,Z)
-S_{1}(Y,Z)S_{2}(X,W).
\end{align*}

We obtain 
\[
g(\mathcal{R}(S)(X,Y)Z,W)
=(S\owedge g)(Y,X,Z,W).
\]
}
\end{remark}

Recall that, for $n>3$, the 
\emph{Weyl tensor field} $\mathrm{W}^{g}$ of $(M,g)$ is given by
\[
\mathrm{W}^{g}
=
R^{g}
-\frac{1}{n-2}\mathcal R(\operatorname{Ric}^g)
+\frac{\rho^g}{(n-1)(n-2)}G.
\]
The \emph{Schouten tensor field} $P^g$ is defined 
by
\[
P^{g}=\frac{1}{n-2}\left(
\mathrm{Ric}^{g}-\frac{\rho^g}{2(n-1)}g
\right).
\]
In other words,
\[
\mathrm{Ric}^{g}=(n-2)P^{g}+\frac{\rho^g}{2(n-1)}g.
\]
The \emph{Cotton tensor field} is 
\[
\mathrm{Cot}^{g}(X,Y)Z=(\nabla^{g}_{X}P^{g})(Y,Z)-(\nabla^{g}_{Y}P^{g})(X,Z).
\]
The Riemannian curvature $R^g$ is expressed as 
\begin{equation}\label{eq:RW}
R^{g}=\mathrm{W}^{g}+\mathcal{R}(P^{g}).
\end{equation}
As is well known,
Riemannian $n$-manifold $(M,g)$~($n>2$)~is locally conformally flat if and only if 
\begin{itemize}
\item $W^g=0$ if $n>3$.
\item $\mathrm{Cot}^{g}=0$ if $n=3$.
\end{itemize}

\subsection{Riemannian manifolds with concircular vector fields}
A vector field $W$ on a Riemannian manifold $(M,g)$ is 
said to be \emph{concircular} if its covariant derivative 
$\nabla^{g}W$ with respect to the Levi-Civita connection $\nabla^g$ 
has the form
$\nabla^{g}W=\lambda\,\mathrm{Id}$ for some smooth function 
$\lambda$ (see \cite{Fi,Yano1}). 
One can see that $\pounds_{W}g=2\lambda g$, 
so every concircular vector field is a conformal vector field. The converse does not hold in general: the concircular condition requires the full covariant derivative of $W$ to be a multiple of the identity, rather than only its symmetric part. 
For the present paper, the differential equation
$\nabla^{g}_{X}W=\lambda X$ 
is more directly relevant. Indeed, differentiating this equation gives
\[
R^{g}(X,Y)W=(d\lambda)(X)Y-(d\lambda)(Y)X.
\]

Thus the existence of a concircular vector field imposes a strong restriction on the Riemannian curvature.

Moreover, the one-form $\omega$ 
metrically dual to $W$ is closed, and 
locally $W=\operatorname{grad}_{g}\,\Psi$ with
\begin{equation}\label{eq:Brink}
\operatorname{Hess}^{g}\Psi=\lambda g,
\quad 
\lambda=\frac{1}{n}\Vec{\Delta}_{g}\Psi,
\quad 
\Vec{\Delta}_{g}\Psi=\mathrm{div}_{g}(\mathrm{grad}_{g}\Psi),
\end{equation}
where $\operatorname{Hess}^{g}\Psi$ is the \emph{Hessian} 
of $\Psi$ defined by
\[
(\operatorname{Hess}^{g}\Psi)(X,Y)=(\nabla^{g}_{X}d\Psi)Y=
X(Y\Psi)-(\nabla^{g}_{X}Y)\Psi.
\]
These identities explain why concircular vector fields naturally arise in curvature characterizations and, in particular, in the study of axiom of spheres. 

\begin{remark}[Concircular geometry]
Concircular vector fields belong to the classical theory of concircular transformations \cite{Yano1}, which is closely related to the geometry of distinguished circles. In Riemannian geometry, this viewpoint is naturally connected with M{\"o}bius geometry. In particular, Osamu Kobayashi and Wada 
\cite{KW} developed a Schwarzian-derivative approach to circular geometry and showed how the notions of concircular and M{\"o}bius geometry are related through the preservation of geodesic circles. 
\end{remark}
The existence of a concircular vector field has a
direct consequence for the local Riemannian geometry.
Indeed, near every point at which the field does not
vanish, the metric admits a local warped product
representation. More precise local descriptions,
including the behavior near zeros of the field, will
be given below in terms of the Brinkmann equation.

\begin{example}
{\rm 
Let $I\subset\mathbb{R}$ be an open interval equipped 
with a Riemannian metric $dt^2$ and $(F,\hat{g})$ an Riemannian 
$(n-1)$-manifold.
Let us consider the warped product
\[
I\times_{\varphi}F=(I\times F,g),\quad g=dt^{2}+\varphi(t)^2\hat{g}.
\]
Then the vector field 
\[
W=\varphi(t)\frac{\partial}{\partial t}
\]
is a concircular vector field on $I\times_{\varphi}F$, indeed 
it satisfies 
\[
\nabla^{g}W=\lambda \,\mathrm{Id},
\quad \lambda(t)=\dot{\varphi}(t).
\]
Let us take a primitive function $\Psi(t)$ of 
$\varphi(t)$, then 
$W=\mathrm{grad}_{g}\Psi$ and 
$\Vec{\Delta}_{g}\Psi=n\ddot{\Psi}(t)=n\dot{\varphi}(t)$.
}
\end{example}

\begin{example}[Euclidean space]{\rm
Let $\mathbb{E}^n$ be the Euclidean $n$-space and
let $t$ denote the Euclidean distance from the origin.
The punctured Euclidean space $M=\mathbb{E}^n\smallsetminus\{0\}$ 
is represented as the warped product
\[
(0,+\infty)\times_{\varphi}\mathbb{S}^{n-1}(c),
\]
where $c>0$ and the warping function is
\[
\varphi(t)=\sqrt{c}\,t.
\]
When $c=1$, this warped product metric is precisely
the standard polar coordinate expression of the
Euclidean metric. Thus
\[
W=\varphi(t)\partial_t
=\sqrt{c}\,t\,\partial_t
\]
is a non-vanishing concircular vector field satisfying
\[
\nabla_XW=\lambda X,
\qquad
\lambda=\sqrt{c}.
\]
}
\end{example}

\begin{example}[Sphere]{\rm
Let $\mathbb{S}^n(k)\subset\mathbb{E}^{n+1}$ be the
$n$-sphere of constant curvature $k$ $(k>0)$.
Fix its north pole $p_0$ and let $t$ denote the
Riemannian distance from $p_0$ with respect to the
induced metric on $\mathbb{S}^n(k)$.
Let $M$ be $\mathbb{S}^n(k)$ with both the north and
south poles removed.
Then $M$ is represented as the warped product
\[
(0,\pi/\sqrt{k})\times_{\varphi}\mathbb{S}^{n-1}(c),
\]
where $c>0$ and the warping function is
\[
\varphi(t)=\sqrt{\frac{c}{k}}\sin(\sqrt{k}t).
\]
Thus
\[
W=\varphi(t)\partial_t
=\sqrt{\frac{c}{k}}\sin(\sqrt{k}t)\partial_t
\]
is a non-vanishing concircular vector field satisfying
\[
\nabla_XW=\lambda X,
\qquad
\lambda=\sqrt{c}\cos(\sqrt{k}t).
\]
}
\end{example}

\begin{example}[Hyperbolic space]{\rm
Let us realize the hyperbolic $n$-space $\mathbb{H}^{n}(k)$
of constant curvature $k$ $(k<0)$ as the hyperquadric
\[
\mathbb{H}^{n}(k)=
\left\{
(x_0,x_1,\dots,x_n)\in\mathbb{E}^{n+1}_{1}
\ \middle|\
-x_0^2+x_1^2+\cdots+x_n^2=1/k,\quad x_0>0
\right\}.
\]
Fix the point $p_0=(1/\sqrt{|k|},0,\dots,0)$
and let 
$t$ denote the Riemannian distance from $p_0$
with respect to the induced metric on $\mathbb{H}^n(k)$.

Set $M=\mathbb{H}^{n}(k)\setminus\{p_0\}$.
Then $M$ is represented as the warped product
$(0,+\infty)\times_{\varphi}\mathbb{S}^{n-1}(c)$,
where $c>0$ and the warping function is
\[
\varphi(t)=\sqrt{\frac{c}{|k|}}
\sinh(\sqrt{|k|}t).
\]
Thus
\[
W=\varphi(t)\partial_t
=\sqrt{\frac{c}{|k|}}\sinh(\sqrt{|k|}t)\partial_t
\]
is a non-vanishing concircular vector field satisfying
\[
\nabla_XW=\lambda X,
\qquad
\lambda=\sqrt{c}\cosh(\sqrt{|k|}t).
\]
}
\end{example}

\begin{remark}[Conformal mappings between Einstein spaces]
The relation between concircular vector fields and conformal geometry is 
also reflected in Brinkmann's classical work on conformal mappings between Einstein spaces. Indeed, 
let $(M,g)$ be an Einstein $n$-manifold of dimension $n>2$. For a smooth positive 
function $\Psi$, Brinkmann \cite{Br2} proved that the conformal chang $g^{\prime}=\Psi^{-2}\,g$ is 
Einstein if and only if $\Psi$ is a solution to \eqref{eq:Brink}.
Brinkmann's work provides a classical geometric context in which concircular vector fields arise naturally from conformal relations between Einstein metrics.
\end{remark}

The following local structure results for solutions of
the Brinkmann equation \eqref{eq:Brink} are due to Brinkmann \cite{Br2}, Fialkow \cite{Fi}, 
and Tashiro \cite{Tashiro} (see also Hiepko \cite{Hi}); we use the formulation and proofs given
by Kühnel \cite[Lemma~12,16,17]{Kuh}.

\begin{theorem}\label{thm:Tashiro}
Let $(M,g)$ be a Riemannian $n$-manifold with $n>2$,
and let $\Psi$ be a nonconstant solution of
\eqref{eq:Brink}.

\begin{enumerate}
\item If $d\Psi_p\ne0$, then there exist local coordinates
$(t,u_1,\ldots,u_{n-1})$ around $p$ such that
$\Psi=\Psi(t)$, $\dot\Psi\ne0$, and
\[
g=dt^2+\dot\Psi(t)^2\hat g,
\]
where $\hat g$ is a Riemannian metric independent of $t$.

\item If $d\Psi_p=0$, then $p$ is an isolated critical point.
Moreover, there exist geodesic polar coordinates
$(t,u_1,\ldots,u_{n-1})$ around $p$ such that
$\Psi=\Psi(t)$ is even,
$\dot\Psi(0)=0$, $\ddot\Psi(0)\ne0$, and
\[
g=dt^2+
\frac{\dot\Psi(t)^2}{\ddot\Psi(0)^2}
g_{\mathbb S^{n-1}},
\]
where $g_{\mathbb{S}^{n-1}}$ is the 
stabdard Riemannian metric of the unit $(n-1)$-sphere 
$\mathbb{S}^{n-1}$.
\end{enumerate}
\end{theorem}

\section{Statistical manifolds}
\subsection{Statistical structures}

A \emph{statistical manifold} is  
defined as a 
triplet $(M,g,\nabla)$ consisting of a Riemannian manifold $(M,g)$ and  
a torsion free linear connection $\nabla$ such that $C:=\nabla g$ is 
totally symmetric (called the \emph{cubic form}) \cite{AmNa}. 
A pair $(g,\nabla)$ is called a statistical structure 
or a Codazzi structure in literature. 
On a statistical manifold $(M,g,\nabla)$, the 
\emph{conjugate connection} $\nabla^{*}$ of 
$\nabla$ with respect to $g$ is determined uniquely by the condition:
\begin{equation}\label{eq:1.1}
X\cdot g(Y,Z)=g(\nabla_{X}Y,Z)
+g(Y,\nabla^{*}_{X}Z),\quad X,Y,Z\in\varGamma(TM).
\end{equation}

Let us introduce the tensor field $K$ (called the \emph{skewness 
operator}) on $M$ by
\[
C(X,Y,Z)=g(K(X,Y),Z).
\]
Moreover, we introduce an endomorphism field $K(X)$ by 
$K(X)Y=K(X,Y)$.

Since $C$ is totally symmetric, we have 
\[
K(X)Y=K(Y)X,\quad 
g(K(X)Y,Z)=g(Y,K(X)Z).
\]
Then linear connection $\nabla$ and its conjugate 
connection $\nabla^{*}$ are 
expressed as
\[
\nabla=\nabla^{g}-\frac{1}{2}K,
\quad 
\nabla^{*}=\nabla^{g}+\frac{1}{2}K,
\]
where $\nabla^g$ 
is the Levi-Civita connection of $g$.

On a Riemannian manifold $(M,g)$, 
the Levi-Civita connection $\nabla^g$ satisfies 
$C=\nabla^{g}g=0$. Hence a Riemannian manifold 
$(M,g,\nabla^g)$ equipped with 
the Levi-Civita connection is regarded as a 
statistical manifold with vanishing cubic form. 

The curvature tensor fields $R$ of the connection $\nabla$ 
and $R^{*}$ of $\nabla^{*}$ are given by
\begin{equation}\label{eq:RandRstar}
R=R^{g}-\frac{1}{2}D+\frac{1}{4}Q,
\quad 
R^{*}=R^{g}+\frac{1}{2}D+\frac{1}{4}Q,
\end{equation}
where $R^{g}$ is the Riemannian curvature of $(M,g)$. 
The tensor fields $D$ and $Q$ are given by
\begin{equation}\label{eq:D-def}
D(X,Y)Z=(\nabla^{g}_{X}K)(Y,Z)-(\nabla^{g}_{Y}K)(X,Z)
\end{equation}
and 
\begin{equation}\label{eq:commmu}
Q(X,Y)Z=[K(X),K(Y)]Z.
\end{equation}
A statistical manifold $(M,g,\nabla)$ is said to be 
\emph{conjugate symmetric} if $R=R^{*}$. 
Clearly, if $K$ is $\nabla^g$-parallel, then $(M,g,\nabla)$ is conjugate symmetric. 
It should be emphasized that if $(M,g,\nabla)$ is conjugate symmetric, then 
the curvature tensor field $R$ is a curvature-like tensor field.

A statistical manifold $(M,g,\nabla)$ is said to be 
of \emph{constant curvature} $k$ if 
the curvature tensor field $R$ has the form \cite{Kurose90}:
\[
R(X,Y)Z=k\,G(X,Y)Z,\quad 
G(X,Y)Z=g(Y,Z)X-g(Z,X)Y.
\]
Here $k$ is a constant. 

The following characterization is due to 
Shimpei Kobayashi and Ohno.

\begin{proposition}[\cite{KO}]
A statistical manifold 
$(M,g,\nabla)$ is of constant curvature if and only if 
it is conjugate symmetric and $\nabla^{*}$ is 
projectively flat.
\end{proposition}

According to Matsuzoe \cite{Matsuzoe}, 
two statistical structures $(g,\nabla)$ and 
$(g^{\prime},\nabla^{\prime})$ on a manifold $M$ are said to be 
\emph{conformally-projectively equivalent} each other if 
there exist two smooth functions $\phi$ and $\psi$ on $M$ satisfying
\begin{equation}\label{eq:CP}
g^{\prime}=e^{\phi+\psi}g,
\quad 
\nabla^{\prime}_{X}Y=\nabla_{X}Y+d\phi(Y)X+d\phi(X)Y-g(X,Y)\,\mathrm{grad}_{g}\,\psi.
\end{equation}

\begin{definition}
{\rm 
A statistical manifold
$(M,g,\nabla)$ is said to be \emph{conformally-projectively flat} if 
for each point $p$ of $M$, there exists
a conformal-projective change $(g,\nabla)\longmapsto
(g^{\prime},\nabla^{\prime})$ such that $\nabla^{\prime}$ is flat in a neighbourhood of $p$.
}
\end{definition}

On the other hand, $(g,\nabla)$ and 
$(g^{\prime},\nabla^{\prime})$ are said to be 
$\alpha$-\emph{conformally equivalent} each other in the sense of Kurose 
\cite{Kurose91,Kurose} if 
there exists a real constant $\alpha$ and a smooth function $\phi$ on $M$ satisfying
\begin{equation}\label{eq:Alpha}
g^{\prime}=e^{\phi}g,
\quad 
\nabla^{\prime}_{X}Y
=\nabla_{X}Y
+\frac{1-\alpha}{2}\left(
d\phi(X)Y+d\phi(Y)X
\right)
-\frac{1+\alpha}{2}g(X,Y)\mathrm{grad}_{g}\,\phi.
\end{equation}
These equivalence relations are derived from realization problem of statistical 
manifolds in the equiaffine space. 

\subsection{Statistical space forms}
For later use, 
we study a specific type of statistical manifolds, here.

\begin{definition}
{\rm A statistical manifold $(M,g,\nabla)$ is said to have 
\emph{divisible cubic form} with quotient one-form $\omega$ if 
its skewness operator $K$ of the form:
\begin{equation}\label{eq:omega-form}
K(X)Y
=
\omega(X)Y+\omega(Y)X+g(X,Y)W,
\qquad
g(W,\cdot)=\omega
\end{equation}
for some one-form $\omega$.
}
\end{definition}
This property was investigated by Noguchi 
\cite{Noguchi}. Noguchi used the terminology 
\emph{special statistical manifold}. 
On the other hand, Min, Ri, 
Kwak and An used the terminology 
\emph{statistical manifold with recurrent metric} 
\cite{MRKA}. The terminology 
divisible cubic form can be seen in 
\cite[pp.~346--347]{NP} and \cite[Definition 6.1]{NS}.

Direct computation shows the following fact.
\begin{proposition}\label{prop:1.3.1}
Let $(M,g,\nabla)$ be a statistical manifold with 
skewness operator $K$ of the form:
\eqref{eq:omega-form}, then 
\begin{align}\label{eq:D}
&\quad D(X,Y)Z
\\
&=d\omega(X,Y)Z+
(\nabla^{g}_{X}\omega)(Z)Y
-
(\nabla^{g}_{Y}\omega)(Z)X
+\{g(Y,Z)\nabla^{g}_{X}W
-g(Z,X)\nabla^{g}_{Y}W\}
\nonumber
\end{align}
and 
\begin{equation}\label{eq:Q}
Q=|W|^2G+\mathcal{R}(\omega\otimes\omega).
\end{equation}
\end{proposition}

The conjugate symmetry 
implies the closedness of the quotient one-form as follows:

\begin{proposition}\label{prop:1.3.0}
Let $(M,g,\nabla)$ be a statistical manifold with skewness 
operator of the form \eqref{eq:omega-form}, then 
the following three conditions are mutually equivalent.
\begin{enumerate}
\item[$(1)$]$\nabla$ is conjugate symmetric, \textit{i.e.}\ $R=R^*$;
\item[$(2)$] $\mathrm{Ric}=\mathrm{Ric}^*$;
\item[$(3)$] $\nabla^{g}\omega=\lambda g$ for some smooth function $\lambda$.
\end{enumerate}
In particular, each of $(1)$, $(2)$, $(3)$ implies $d\omega=0$.
\end{proposition}
\begin{proof}
We know that the conjugate symmetry is equivalent to the vanishing 
of $D$. 
Set $H(X,Y):=(\nabla^{g}_{X}\omega)Y$. Then we have
\[
(\nabla^{g}_{X}K)(Y,Z)=H(X,Y)Z+H(X,Z)Y+g(Y,Z)\nabla^{g}_{X}W,
\]
thus the formula \eqref{eq:D} is rewritten as:

\begin{equation}\label{eq:D-formula}
D(X,Y)Z=d\omega(X,Y)Z+H(X,Z)Y-H(Y,Z)X+g(Y,Z)\nabla^{g}_XW
-g(X,Z)\nabla^{g}_YW. 
\end{equation}

\noindent $(1)\Rightarrow (2)$:
If $R=R^{*}$, then taking the trace of $X\longmapsto R(X,Y)Z-R^{*}(X,Y)Z$ gives 
$\mathrm{Ric}=\mathrm{Ric}^{*}$.

\noindent $(2) \Rightarrow (3)$: 
Let $\{e_i\}$ be a local $g$-orthonormal frame field. 
Then, from \eqref{eq:D-formula}, we get:
\begin{align*}
\sum_{i=1}^{n} g(D(e_i,Y)Z,e_i)
&= d\omega(Z,Y)+H(Y,Z)-nH(Y,Z)+(\mathrm{tr}\, H)\,g(Y,Z)-H(Y,Z)\\
&= -d\omega(Y,Z)-nH(Y,Z)+(\mathrm{tr}\, H)\,g(Y,Z).
\end{align*}
Since $R-R^*=-D$,
\[
(\mathrm{Ric}-\mathrm{Ric}^*)(Y,Z)=d\omega(Y,Z)+nH(Y,Z)-(\mathrm{tr}\,H)\,g(Y,Z).
\]
Decompose $H=\mathrm{Sym}\,H+\frac{1}{2}d\omega$ with 
$\mathrm{Sym}\,H$ the \emph{symmetric part} of $H$. Then
\[
(\mathrm{Ric}-\mathrm{Ric}^*)(Y,Z)=\Bigl(1+\tfrac{n}{2}\Bigr)
d\omega(Y,Z)+\bigl(n(\mathrm{Sym}\,H)(Y,Z)-(\mathrm{tr}\,H)\,g(Y,Z)\bigr).
\]
The first term is skew-symmetric and the second is symmetric in $(Y,Z)$.
If $\mathrm{Ric}=\mathrm{Ric}^*$, both vanish. Since $1+\frac{n}{2}\neq0$, 
we get $d\omega=0$,
so $H=\mathrm{Sym}\,H$, and $nH=(\mathrm{tr}\, H)\,g$. 
Setting $\lambda=(\mathrm{tr}\,H)/n$ yields
$\nabla^{g}\omega=\lambda g$.

\noindent $(3) \Rightarrow (1)$:
If $\nabla^{g}\omega=\lambda g$, then $H=\lambda g$ and $\nabla^g_XW=\lambda X$ for all $X$.
In particular $H$ is symmetric, so $d\omega=0$. Substituting into 
\eqref{eq:D-formula}:
\[
D(X,Y)Z=\lambda\bigl\{g(X,Z)Y-g(Y,Z)X+g(Y,Z)X-g(X,Z)Y\bigr\}=0 .
\]
Hence $R=R^{*}$, \textit{i.e.}\ (1) holds.
This completes the proof. 
\end{proof}

Under the assumption of conjugate symmetry, we obtain the 
following result.

\begin{corollary}\label{cor:1.3.2}
Let $(M,g,\nabla)$ be a statistical manifold with divisible 
cubic form and quotient one-form $\omega$. 
Assume that $(M,g,\nabla)$ is conjugate symmetric, 
then  
the Ricci tensor field $\mathrm{Ric}$ is given by
\begin{equation}\label{eq:RicciFormula}
\mathrm{Ric}=\mathrm{Ric}^{g}
+\frac{n}{4}|W|^{2}g+\frac{n-2}{4}\omega\otimes\omega.
\end{equation}
\end{corollary}
\begin{proof}
Since $(M,g,\nabla)$ is 
conjugate symmetric, 
$R=R^{g}+Q/4$. By using 
\eqref{eq:Q}, we get
\[
\mathrm{Ric}(Q)(Y,Z)=
n|W|^{2}g(Y,Z)+(n-2)\omega(Y)\omega(Z).
\]
\end{proof}

Let us consider 
conformal-projective changes.

\begin{proposition}\label{prop:divCP}
The divisibility of $C$ is invariant under the 
conformal-projective changes.
\end{proposition}
\begin{proof}
Assume that $C$ is divisible with quotient one-form $\omega$. 
Perform the conformal-projective change of $(g,\nabla)$ by $(\phi,\psi)$ and set 
$u:=(\phi+\psi)/2$ and $\mu:=\phi-\psi$.
Then the cubic form $C^{\prime}$ of the deformed structure $(g^{\prime},\nabla^{\prime})$ is 
computed as
\begin{align*}
C^{\prime}(X,Y,Z)=&(\nabla^{\prime}_{X}g^{\prime})(Y,Z)
\\
=&e^{2u}\{(2du)(X)g(Y,Z)+Xg(Y,Z)
-g(\nabla^{\prime}_{X}Y,Z)-g(Y,\nabla^{\prime}_{X}Z)
\}
\\
=&e^{2u}\{C(X,Y,Z)-d\mu(X)g(Y,Z)
-d\mu(Y)g(Z,X)
-d\mu(Z)g(X,Y)\}.
\end{align*}
Inserting \eqref{eq:omega-form} into the above formula, we get
\[
C^{\prime}(X,Y,Z)
=\omega^{\prime}(X)g^{\prime}(Y,Z)
+\omega^{\prime}(Y)g^{\prime}(Z,X)
+\omega^{\prime}(Z)g^{\prime}(X,Y),
\]
where
\[
\omega^{\prime}:=\omega-d\mu=\omega-d(\phi-\psi).
\]
The $g^{\prime}$-metrical dual vector field of $\omega^{\prime}$ is 
computed as 
\[
W^{\prime}=e^{-2u}(W-\mathrm{grad}_{g}\,\mu).
\]
Moreover, the skewness operator is given by
\[
K^{\prime}(X)Y=\omega^{\prime}(X)Y
+\omega^{\prime}(Y)X
+g^{\prime}(X,Y)W^{\prime}.
\]
Thus $C^{\prime}$ is divisible by $g^{\prime}$ with quotient 
$\omega^{\prime}$.
\end{proof}
The transformation law:
\begin{equation}\label{eq:g-omega-gauge}
(g,\omega)\longmapsto (e^{\phi+\psi}g,\omega-d(\phi-\psi))
\end{equation}
may be regarded as a kind 
of gauge transformation (see Remark \ref{rem:Kurose}).

Next, we prove the following proposition.

\begin{proposition}\label{prop:CPLC}
Let $(M,g,\nabla)$ be a statistical manifold with 
skewness operator $K$. Let $\phi,\psi$ be smooth functions on $M$
and put $u=\tfrac{1}{2}(\phi+\psi)$. Perform the conformal change $g^{\prime}=e^{2u}g$. 
Then the following are equivalent{\rm:}
\begin{enumerate}
\item[$(\text{a})$] The statistical structure  
$(g,\nabla)$ is conformally-projectively equivalent to $(g^{\prime},\nabla^{g^{\prime}})$ 
via $(\phi,\psi)$.
\item[$(\text{b})$] the skewness operator $K$ is of the form \eqref{eq:omega-form}
with $\omega=d(\phi-\psi)$.
\end{enumerate}
In particular, if $K$ is of the form in $(\text{b})$ with $\omega$ closed, then, locally,
writing $\omega=d\mu$, for every smooth function $u$, the statistical manifold
$(M,g,\nabla)$ is conformally-projectively equivalent to
$(M,g^{\prime},\nabla^{g^{\prime}})$ 
\[
g^{\prime}=e^{2u}g,\quad \phi=u+\frac{1}{2}\mu,\qquad \psi=u-\frac{1}{2}\mu .
\]
\end{proposition}

\begin{proof}
Let $g'=e^{2u}g$. The Levi-Civita connection of $g'$ is given by
\eqref{eq:WC}. 
Note that $\phi+\psi=2u$, hence $e^{\phi+\psi}g=g'$, so in both (a) and (b)
the metric part of the equivalence is automatically satisfied.
Moreover, $\phi-\psi=2(\phi-u)=2(u-\psi)$.

\smallskip
\noindent\textbf{(b) $\Rightarrow$ (a).}
Assume (b) with $\omega=d(\phi-\psi)$, so that $W=\mathrm{grad}_g(\phi-\psi)$. Then
\[
\nabla_XY=\nabla^{g}_XY-\tfrac{1}{2}d(\phi-\psi)(Y)X-\tfrac12 d(\phi-\psi)(X)Y
-\tfrac12 g(X,Y)\,\mathrm{grad}_g(\phi-\psi).
\]
Define $\nabla'$ by \eqref{eq:CP}. Then
\begin{align*}
\nabla'_XY
&=\nabla^{g}_XY+\bigl(d\phi-\tfrac12 d(\phi-\psi)\bigr)(Y)X
+\bigl(d\phi-\tfrac12 d(\phi-\psi)\bigr)(X)Y\\
&\qquad-g(X,Y)\Bigl(\mathrm{grad}_g\psi+\tfrac12\mathrm{grad}_g(\phi-\psi)\Bigr).
\end{align*}
Since
\[
d\phi-\tfrac{1}{2}d(\phi-\psi)=\tfrac{1}{2}d(\phi+\psi)=du,\qquad
\mathrm{grad}_g\psi+\tfrac{1}{2}\mathrm{grad}_g(\phi-\psi)=\tfrac{1}{2}\mathrm{grad}_g(\phi+\psi)=\mathrm{grad}_{g}u,
\]
we obtain
\[
\nabla^{\prime}_XY=\nabla^{g}_XY+du(Y)X+du(X)Y-g(X,Y)\,\mathrm{grad}_g u=\nabla^{g^{\prime}}_XY
\]
by \eqref{eq:WC}. Together with $g^{\prime}=e^{\phi+\psi}g$, this is (a).

\smallskip
\noindent\textbf{(a) $\Rightarrow$ (b).}
Assume (a), \textit{i.e.}\ $g'=e^{\phi+\psi}g$ and $\nabla^{g'}$ is obtained from
$\nabla$ by \eqref{eq:CP}. Solving \eqref{eq:CP} for $\nabla$ and using \eqref{eq:WC},
\begin{align*}
\nabla_XY
&=\nabla^{g'}_XY-d\phi(Y)X-d\phi(X)Y+g(X,Y)\,\mathrm{grad}_g\psi\\
&=\nabla^{g}_XY+(du-d\phi)(Y)X+(du-d\phi)(X)Y-g(X,Y)\,\mathrm{grad}_g(u-\psi).
\end{align*}
Since $u-\phi=\tfrac12(\psi-\phi)$ and $u-\psi=\tfrac12(\phi-\psi)$, this reads
\[
\nabla_XY=\nabla^{g}_XY-\tfrac12 d(\phi-\psi)(Y)X-\tfrac12 d(\phi-\psi)(X)Y
-\tfrac12 g(X,Y)\,\mathrm{grad}_g(\phi-\psi).
\]
Comparing with $\nabla=\nabla^{g}-\tfrac12K$, we get
$K(X)Y=\omega(X)Y+\omega(Y)X+g(X,Y)W$ with $\omega=d(\phi-\psi)$.

\smallskip

If $\omega=d\mu$ locally, then for any smooth function $u$ the functions
$\phi=u+\tfrac12\mu$ and $\psi=u-\tfrac12\mu$ satisfy
$\phi+\psi=2u$ and $\phi-\psi=\mu$, so $d(\phi-\psi)=\omega$.
Hence (b) holds, and (b)$\Rightarrow$(a) gives the claim.
\end{proof}

\begin{remark}
If one prescribes $\omega=2du$ for the same $u$ with $\tilde g=e^{2u}g$,
then Proposition~\ref{prop:CPLC} shows that $(g,\nabla)$ is
conformally-projectively equivalent to $(\tilde g,\nabla^{\tilde g})$ via
$(\phi,\psi)=(2u,0)$. Without prescribing $(\phi,\psi)$ the
converse fails: for $\nabla=\nabla^g$ (\textit{i.e.}\ $\omega=0$) and any $u$,
the choice $\phi=\psi=u$ gives such an equivalence.
\end{remark}
Under the assumption of conformal flatness, we obtain the 
following result.

\begin{corollary}\label{cor:CPflat}
A statistical manifold $(M,g,\nabla)$ is locally conformally-projectively equivalent to a flat
Riemannian manifold with trivial skewness operator if and only if
$g$ is locally conformally flat and has divisible cubic form with 
closed quotient one-form $\omega$.
\end{corollary}

\begin{proof}
($\Leftarrow$) Since $\omega$ is closed, locally $\omega=d\mu$. Since $g$ is
conformally flat, there is a local function $u$ such that $g'=e^{2u}g$ is flat.
By Proposition~\ref{prop:CPLC}, $(g,\nabla)$ is conformally-projectively equivalent
to $(g',\nabla^{g'})$ via $\phi=u+\frac{1}{2}\mu$, $\psi=u-\frac12\mu$.
The curvature of $\nabla^{g'}$ is the Riemannian curvature of $g'$, hence zero,
and its skewness operator is trivial.

($\Rightarrow$) Suppose $(g,\nabla)$ is conformally-projectively equivalent
to $(g',\nabla^{g'})$ with $g'$ flat, \textit{i.e.}\ $g'=e^{\phi+\psi}g$ and \eqref{eq:CP} holds
with $\nabla'=\nabla^{g'}$, for some functions $\phi,\psi$. Then $g=e^{-(\phi+\psi)}g'$
is locally conformally flat. Put $u=\frac{1}{2}(\phi+\psi)$; then
$g'=e^{2u}g$, and (a) of Proposition~\ref{prop:CPLC} holds.
Hence (b) holds, \textit{i.e.}\ $K$ has the form \eqref{eq:omega-form} with $\omega=d(\phi-\psi)$, which is exact,
in particular closed.
\end{proof}

If we assume, in addition, $(M,g,\nabla)$ is 
of constant curvature in the 
preceding corollary, we obtain: 

\begin{corollary}\label{lem:special-K}
Let $(M,g,\nabla)$ be a statistical manifold 
of constant curvature $k$. 
Assume that the cubic form $C$ 
is 
divisible by $g$ with quotient one-form 
$\omega$, then 
the $g$-metrical dual vector field $W$ of 
$\omega$ is a concircular vector field of $(M,g)$. 
Moreover,
\[
\operatorname{Ric}^g
=
\left((n-1)k-\frac{n}{4}|W|^2\right)g
-\frac{n-2}{4}\omega\otimes\omega.
\]
\end{corollary}

\begin{proof}
Since $(M,g,\nabla)$ is of constant curvature $k$, 
$(M,g,\nabla)$ is conjugate-symmetric. By 
Proposition \ref{prop:1.3.0}, $\omega$ is closed and 
$\nabla^{g}\omega=\lambda\,g$, hence 
we get 
$\nabla^{g}W=\lambda\,\mathrm{Id}$. 

Finally, by using \eqref{eq:RicciFormula}, we obtain
\[
\operatorname{Ric}^g
=
(n-1)kg
-\frac14
\left(
n|W|^2g+(n-2)\omega\otimes\omega
\right),
\]
which gives the stated formula.
\end{proof}

The concircularity of $W$ implies the closedness of $\omega$.
Before to prove this fact, we introduce the following notion:

\begin{definition}{\rm
We say that a statistical manifold $(M,g,\nabla)$ 
of dimension $n\geq3$ with skewness $K$ is a \emph{statistical space form of constant curvature $k$} if
\begin{enumerate}[label=\textup{(S\arabic*)}]
\item there exists a concircular vector field $W$ on $M$ ($\nabla^{g} W=\lambda\,\mathrm{Id}$).
\item $K$ has the form \eqref{eq:omega-form}{\rm;}
\item $(M,g,\nabla)$ is of constant curvature $k$.
\end{enumerate}
}
\end{definition}

\begin{lemma}\label{lem:basic}
Assume that $(M,g,\nabla)$ satisfies 
the condition \textup{(S1)} and \textup{(S2)}, and put $s=|W|^2$. Then:
\begin{enumerate}[label=\textup{(\arabic*)}]
\item $d\omega=0$, $\nabla^{g}\omega=\lambda g$, 
$ds=2\lambda\,\omega$, and $D=0$; in particular $R=R^g+\tfrac{1}{4}Q$ and $R=R^*$.
\item If moreover \textup{(S3)} holds, then $R^g=\mathcal{R}(P)$ with
\begin{equation}\label{eq:P}
P=\Big(\frac k2-\frac s8\Big)g-\frac{1}{4}\,\omega\otimes\omega .
\end{equation}
Consequently $P$ is the Schouten tensor of $g$ and $g$ is locally conformally flat.
\end{enumerate}
\end{lemma}

\begin{proof}
(1) Since $K$ has the form \eqref{eq:omega-form}, $D$ is given by 
\eqref{eq:D}. Next, by the concircularity of $W$ is rewritten as
$\nabla^{g}\omega=\lambda g$. Thus is symmetric, so we have 
$d\omega=0$, and $ds=2g(\nabla^g W,W)=2\lambda\omega$. 
Inserting these data into \eqref{eq:D}, we get $D=0$. 
By \eqref{eq:RandRstar}, we have 
$R=R^{g}+\tfrac{1}{4}Q$ and $R=R^{*}$.

\noindent 
(2) Assume that $R=kG$, then by \eqref{eq:Q},
\[
R^g=kG-\tfrac{1}{4}Q=\big(k-\tfrac{s}{4}\big)
\tfrac{1}{2}\mathcal{R}(g)
-\tfrac{1}{4}\mathcal{R}(\omega\otimes\omega)=\mathcal{R}(P).
\]
Since $\mathrm{Ric}(\mathcal{R}(S))=(n-2)S+(\mathrm{tr}_g S)\,g$, the map 
$S\mapsto\mathrm{Ric}(\mathcal{R}(S))$ is injective for $n\ge3$, so $P$ 
coincides with the Schouten tensor $P^g$ of $g$. 
For $n\ge4$ the Weyl tensor therefore vanishes. Hence 
$(M,g)$ is locally conformally flat. 

For $n=3$ we compute the Cotton tensor field, using $d(\tfrac k2-\tfrac s8)=-\tfrac\lambda4\omega$ and $\nabla^g\omega=\lambda g$:
\begin{align*}
& \quad \mathrm{Cot}^{g}(X,Y)Z
\\
&=(\nabla^g_XP)(Y,Z)-(\nabla^g_YP)(X,Z)\\
&=-\tfrac{\lambda}{4}\{\omega(X)g(Y,Z)-\omega(Y)g(X,Z)\}
-\tfrac{\lambda}{4}\{g(X,Z)\omega(Y)-g(Y,Z)\omega(X)\}=0.
\end{align*}
Hence $(M,g)$ is locally conformally flat.
\end{proof}

Now we arrive at the following fundamental theorem.
\begin{theorem}
Let $(M,g,\nabla)$ be a statistical space form, then 
it is locally conformally-projectively equivalent 
to a flat Riemannian manifold with 
trivial skewness operator.
\end{theorem}
\begin{proof}
The underlying Riemannian manifold of a statistical space form is 
locally conformally flat. Corollary \ref{cor:CPflat} implies the 
result.
\end{proof}

\begin{example}
{\rm The converse of the preceding theorem is false in general. 
Let $g_0=dx^2+dy^2$ be the Euclidean metric on 
$\mathbb R^2(x,y)$, Take a smooth function $\phi_0(x,y)=x^2$. Define
\[
g=e^{-\phi_0}g_0,\qquad
\nabla_{X}Y=\nabla^{g_0}_{X}Y+g_0(X,Y)\operatorname{grad}_{g_0}\phi_0.
\]
Then $(g,\nabla)$ is a statistical structure. 
By the definition of conformal-projective equivalence, 
it is locally conformally-projectively equivalent to the flat 
Riemannian structure $(g_0,\nabla^{g_0})$, whose skewness operator vanishes.

On the other hand, the skewness operator of $(g,\nabla)$ is
\[
K(X)Y=-2(\nabla_{X}Y-\nabla^{g}_{X}Y)=
-d\phi_{0}(X)Y-d\phi_{0}(Y)X
-g_0(X,Y)\operatorname{grad}_{g_0}\phi_{0}.
\]
In particular, its cubic form is divisible by $g$ with quotient 
one-form $\omega=-d\phi_0$ that is closed.

On the other hand, we have 
\[
R(\partial_x,\partial_y)\partial_x=0,
\qquad
R(\partial_x,\partial_y)\partial_y
=(2+4x^2)\partial_x.
\]
These identities are \emph{incompatible} with the constant-curvature condition 
$R=kG$.
Thus conformal-projective equivalence to a flat Riemannian structure with trivial skewness operator does not, by itself, imply that the original statistical structure is a statistical space form.
}
\end{example}

\section{Submanifolds: statistical structure approach}
\subsection{The induced statistical structure}
Let $N$ be an $r$-manifold, $(M,g,\nabla)$ a statistical $n$-manifold and 
$f:N\to M$ an immersion. Then $(g,\nabla)$ induces a 
statistical structure on $N$ by $f^{*}g$ and 
\begin{equation}\label{eq:Ncon}
h(\overline{\nabla}_{X}Y,Z)
=g(\nabla^{f}_{X}df(Y),df(Z)),
\quad 
X,Y,Z\in\varGamma(TN).
\end{equation}
Here $\nabla^f$ is the connection on 
$f^{*}TM$ induced from $f$ and $\nabla$.
The pair $(f^{*}g,\overline{\nabla})$ is called 
the statistical structure on $N$ induced by $f$. 

\begin{remark}[Notational convention]
{\rm When $N$ is a subset of $M$ with inclusion map $\iota$, 
then we will denote simply $\iota_{*}X$ by $X$ for any vector field (as well as tangent vector) $X$.
}
\end{remark}

\begin{definition}
{\rm An immersion $f:(N,h,{}^N \nabla)\to 
(M,g,\nabla)$ of a statistical manifold $(N,h,{}^N \nabla)$ into 
$(M,g,\nabla)$ is said to be a \emph{statistical immersion}
if $(f^{*}g,\overline{\nabla})=(h,{}^N \nabla)$.
}
\end{definition}
We denote by $K^N$ the skewness operator of $(N,h,{}^N \nabla )$. 
The corresponding cubic form is denoted by $C^{N}$.

At any point $p\in N$,
we have the orthogonal splitting
\[
T_{f(p)}M=f_{*p}(T_{p}N)\oplus
(f_{*p}(T_{p}N))^{\perp}
\]
with respect to $g$. 
The orthogonal complement 
\[
T^{\perp}_{p}N:=(f_{*p}(T_{p}N))^{\perp}
=\{
V_p\in T_{f(p)}M\>|\>g_{f(p)}(V_p,f_{*p}X_p)=0,\>\>\>\forall X_p\in T_pN
\}
\]
is called the \emph{normal space} of $N$ at $p$. 
Then by the implicit function theorem, 
\[
T^{\perp}N=\bigcup_{p\in N}T_{p}^{\perp}N
\]
is a vector bundle over $N$ which is called the 
\emph{normal bundle} of $(N,f)$. 
A section $V$ of $T^{\perp}N$ is called a \emph{normal vector field}. 
For any section $V\in\varGamma(f^{*}TM)$, we use the notation
\[
V=V^{\top}+V^{\perp},
\]
where $V^{\top}$ is tangent to $N$ and $V^{\perp}$ is perpendicular to $N$.

Now, let $\nabla^{g,f}$ the connection of $f^{*}TM$ induced by $f$ with respect to $\nabla^{g}$.
With respect to the metric $g$, we obtain the 
orthogonal splitting (\emph{metrical Gauss formula}):
\[
\nabla^{g,f}_{X}f_{*}Y=f_{*}(\nabla^{h}_{X}Y)+\mathrm{I\!I}^{g,h}(X,Y),
\]
where 
\[
\mathrm{I\!I}^{g,h}(X,Y)=(\nabla^{g}df)(Y;X)=\nabla^{g,f}_{X}df(Y)
-df(\nabla^{h}_XY)
\]
is the second fundamental form 
of $f$ with respect to $(\nabla^h,\nabla^{g})$. 
This second fundamental form is called the \emph{metrical second fundamental form}.

\subsection{Gauss formula}
Next, we decompose $\nabla^{f}_{X}df(Y)$ as 
\[
\nabla^{f}_{X}df(Y)=(\nabla^{f}_{X}df(Y))^{\top}
+(\nabla^{f}_{X}df(Y))^{\perp}.
\] 
Let us determine the tangential component 
$(\nabla^{f}_{X}df(Y))^{\top}$ and the normal 
component 
\newline
\noindent
$(\nabla^{f}_{X}df(Y))^{\perp}$.

First, we decompose $\nabla^{f}_{X}df(Y)$ as 
\[
\nabla^{f}_{X}df(Y)=\nabla^{g,f}_{X}df(Y)-\frac{1}{2}\{(f^{*}K)(X,Y)
\}^{\top}-\frac{1}{2}\{(f^{*}K)(X,Y)
\}^{\perp}.
\]
Inserting the metrical Gauss formula into this formula, 
we get
\begin{align*}
\nabla^{f}_{X}df(Y)=&f_{*}(\nabla^{h}_{X}Y)+\mathrm{I\!I}^{g,h}(X,Y)
-\frac{1}{2}\{(f^{*}K)(X,Y)
\}^{\top}-\frac{1}{2}\{(f^{*}K)(X,Y)
\}^{\perp}.
\end{align*}
Hence we obtain
\begin{align*}
(\nabla^{f}_{X}df(Y))^{\top}&=
f_{*}(\nabla^{h}_{X}Y)-\frac{1}{2}\{(f^{*}K)(X,Y)
\}^{\top}
\\
(\nabla^{f}_{X}df(Y))^{\perp}&=
\mathrm{I\!I}^{g,h}(X,Y)
-\frac{1}{2}\{(f^{*}K)(X,Y)
\}^{\perp},
\end{align*}
respectively.

Combining the metrical Gauss formula and 
\eqref{eq:Ncon}, 
we have 
\[
h({}^{N}\nabla_{X}Y,Z)=
g(f_{*}(\nabla^{h}_{X}Y)-\tfrac{1}{2}\{(f^{*}K)(X,Y)
\}^{\top},f_{*}Z).
\]
Thus we obtain,
\begin{equation}
df(K^{N}(X)Y)=\{(f^{*}K)(X,Y)\}^{\top}.
\end{equation}
Thus the metrical Gauss formula is rewritten as the $\nabla$-\emph{Gauss formula}:
\[
\nabla^{f}_{X}f_{*}Y=f_{*}({}^{N}\nabla_{X}Y)+\mathrm{I\!I}(X,Y),
\]
where 
\begin{equation}\label{eq:II}
\mathrm{I\!I}(X,Y)=\mathrm{I\!I}^{g,h}(X,Y)
-\frac{1}{2}\{(f^{*}K)(X,Y)
\}^{\perp}.
\end{equation}
The vector valued symmetric tensor field $\mathrm{I\!I}$ coincides 
with second fundamental form with respect to $({}^N\nabla,\nabla)$
and called the $\nabla$-\emph{second fundamental form}.

\subsection{Normal connection}
For any normal vector field $\xi$, we have the 
orthogonal splitting (\emph{Weingarten formula}):
\[
\nabla_{X}^{f}\xi=-f_{*}(A_{\xi}X)+{}^{\perp}\nabla_{X}\xi,
\]
where $A_{\xi}X\in\varGamma(TN)$ and 
${}^{\perp}\nabla_{X}\xi\in\varGamma (T^{\perp}N)$. 
The endomorphism field $A_{\xi}$ is called the 
\emph{Weingarten operator} associated to $\xi$ with respect to $({}^N\nabla,\nabla)$.

This splitting 
induces a linear connection ${}^{\perp}\nabla$ on the normal bundle. 
The connection ${}^{\perp}\nabla$ 
is called the \emph{normal connection} of $N$ with respect to $({}^N\nabla,\nabla)$ or 
$({}^N\nabla,\nabla)$-\emph{normal connection}, in short.

With respect to the Levi-Civita connection, we have the 
\emph{metrical Weingarten formula}:
\[
\nabla^{g,f}_{X}\xi=-f_{*}(A^{g}_{\xi}X)+{}^{\perp}\nabla^{g}_{X}\xi.
\]
Comparing this with Weingarten formula, we obtain

\[
f_{*}(A_{\xi} X) = f_{*}(A^g_{\xi} X) + \frac{1}{2}(K(f_{*}X)\xi)^\top,
\quad {}^{\perp}\nabla_{X}\xi={}^{\perp}\nabla^{g}_{X}\xi-\frac{1}{2}(K(f_{*}X)\xi)^\perp.
\]

\subsection{Conjugate connection}
We may replace the connection $\nabla$ by its 
conjugate connection $\nabla^{*}$. Denote 
by $\nabla^{*,f}$ the connection 
of $f^{*}TM$ induced from $\nabla^{*}$ and 
${}^N\nabla^{*}$ the conjugate 
connection of ${}^N\nabla$, then we obtain 
\[
\nabla^{*,f}_{X}f_{*}Y=f_{*}({}^{N}\nabla^{*}_{X}Y)+\mathrm{I\!I}^{*}(X,Y),
\]
where 
\begin{equation}\label{eq:IIstar}
\mathrm{I\!I}^{*}(X,Y)=\mathrm{I\!I}^{g,h}(X,Y)
+\frac{1}{2}\{(f^{*}K)(X)Y
\}^{\perp}.
\end{equation}
The vector valued symmetric tensor field $\mathrm{I\!I}^{*}$ is called 
the $\nabla^{*}$-\emph{second fundamental form}.
Note that we have
\begin{equation}\label{eq:IIsum}
\mathrm{I\!I}+\mathrm{I\!I}^{*}=2\mathrm{I\!I}^{g,h}.
\end{equation}

Denote the connection on the normal bundle induced from $\nabla^{*}$ by ${}^{\perp}\nabla^{*}$, then we obtain:
\[
X\cdot g(\xi,\eta)
=
g({}^{\perp}\nabla_{X}\xi,\eta)
+
g(\xi,{}^{\perp}\nabla^{*}_{X}\eta),
\quad 
X\in\varGamma(TN),\,\,
\xi,\eta\in\varGamma(T^{\perp}N).
\]
Moreover, we have
\[
-f_{*}(A^{*}_{\xi}X)=-f_{*}(A_{\xi}X)+(K(f_{*}X)\xi)^{\top},
\quad 
{}^{\perp}\nabla^{*}_{X}\xi={}^{\perp}\nabla_{X}\xi+(K(f_{*}X)\xi)^{\perp},
\]
\[
g(\mathrm{I\!I}(X,Y),\xi)=h(A^{*}_{\xi}X,Y),\quad 
g(\mathrm{I\!I}^{*}(X,Y),\xi)=h(A_{\xi}X,Y)
\]
for all $X,Y\in\varGamma(TN)$ and 
$\xi\in\varGamma(T^{\perp}N)$.

\subsection{The fundamental equations}
The normal curvature tensor fields 
${}^{\perp}R$ and ${}^{\perp}R^{*}$ by
\begin{align*}
{}^{\perp}R(X,Y)\xi=&{}^{\perp}\nabla_{X}{}^{\perp}\nabla_{Y}\xi-{}^{\perp}\nabla_{Y}{}^{\perp}\nabla_{X}\xi
-{}^{\perp}\nabla_{[X,Y]}\xi,
\\
{}^{\perp}R^{*}(X,Y)\xi=&{}^{\perp}\nabla^{*}_{X}{}^{\perp}\nabla^{*}_{Y}\xi
-{}^{\perp}\nabla^{*}_{Y}{}^{\perp}\nabla^{*}_{X}\xi
-{}^{\perp}\nabla^{*}_{[X,Y]}\xi,
\end{align*}
for $X,Y\in\varGamma(TN)$ and $\xi\in\varGamma(T^{\perp}N)$.

Let us introduce the covariant derivatives 
$\nabla\mathrm{I\!I}$  and $\nabla A$ by 
\begin{align*}
(\nabla_{X}\mathrm{I\!I})(Y,Z)=&{}^{\perp}\nabla_{X}\mathrm{I\!I}(Y,Z)
-\mathrm{I\!I}({}^N\nabla_{X}Y,Z)-\mathrm{I\!I}(Y,{}^N\nabla_{X}Z),
\\
(\nabla_{X} A)(\xi,Y)=&
\nabla_{X}(A_{\xi}Y)-A_{{}^{\perp}\nabla_{X}\xi}Y-A_{\xi}(\nabla_{X}Y).
\end{align*}

Then we obtain the following fundamental equations (\emph{Gauss-Codazzi-Ricci equations}) \cite{Vos}: 
\begin{align}
(R(X,Y)Z)^{\top}=&
R^{N}(X,Y)Z-A_{\mathrm{I\!I}(Y,Z)}X+A_{\mathrm{I\!I}(X,Z)}Y,\\
(R(X,Y)Z)^{\perp}=&
(\nabla_{X}\mathrm{I\!I})(Y,Z)-(\nabla_{Y}\mathrm{I\!I})(X,Z),
\\
(R(X,Y)\xi)^{\top}=&
(\nabla_{Y}A)(\xi,X)-(\nabla_{X}A)(\xi,Y),
\\
(R(X,Y)\xi)^{\perp}=&
R^{\perp}(X,Y)\xi-\mathrm{I\!I}(X,A_{\xi}Y)+\mathrm{I\!I}(Y,A_{\xi}X).
\end{align}

\subsection{Some classes of statistical submanifolds}
Following \cite{Furuhata}, we introduce the \emph{mean curvature vector field} $H$ and 
the \emph{conjugate mean curvature vector field} $H^*$ by
\[
H=\frac{1}{r}\mathrm{tr}_{h}\mathrm{I\!I},
\quad 
H^{*}=\frac{1}{r}\mathrm{tr}_{h}\mathrm{I\!I}^{*}.
\]
The \emph{metrical mean curvature} $H^g$ is defined by 
$H^{g}=(\mathrm{tr}_{h}\mathrm{I\!I}^{g,h})/r$.
Clearly, 
\begin{equation}
H^{g}=\frac{1}{2}(H+H^{*}).
\end{equation}
On the other hand, we have
\begin{equation}
H^{*}-H=\frac1r\mathrm{tr}_{h}(f^{*}K)^{\perp}.
\end{equation}

\begin{definition}{\rm 
A statistical submanifold is said to be 
\begin{itemize}
\item \emph{doubly auto-parallel} \cite{UO,OIT} or 
\emph{doubly totally geodesic} \cite{Furuhata} if 
$\mathrm{I\!I}=\mathrm{I\!I}^{*}=0$ .
\item \emph{doubly minimal} if $H=H^{*}=0$.
\item \emph{doubly totally umbilic} if 
$\mathrm{I\!I}=h\otimes H$ and $\mathrm{I\!I}^{*}=h\otimes H^{*}$.
\end{itemize}}
\end{definition}

One can see that $f$ is $\nabla$-totally geodesic 
if and only if it satisfies:
\[
\mathrm{I\!I}^{g,h}(X, Y) = \frac{1}{2}(K(f_{*}X)f_{*}Y)^\perp.
\]
Analogously, 
$f$ is $\nabla^*$-totally geodesic 
if and only if it satisfies:
\[
\mathrm{I\!I}^{g,h}(X, Y) = -\frac{1}{2}(K(f_{*}X)f_{*}Y)^\perp.
\]
Thus we obtain
\begin{proposition}\label{prop:2.1}
Let $f:N\to M$ be a statistical immersion, then it is 
doubly totally geodesic if and only if 
\begin{enumerate}
\item $f:(N,h)\to (M,g)$ is a totally geodesic isometric immersion and 
\item $(K(f_{*}X)f_{*}Y)^\perp=0$ for any vector fields $X$ and $Y$ on $N$.
\end{enumerate}
\end{proposition}
In case $N\subset M$ and $f=\iota$ is the inclusion map, 
then $N$ is doubly totally geodesic if and only if 
$N$ is a totally geodesic submanifold of $(M,g)$ and, in addition, satisfies
\begin{equation}\label{eq:DTG}
K(TN,TN)\subset TN.
\end{equation}
Although the notion of doubly totally geodesic submanifolds is intended
as a statistical generalization of the Riemannian notion of totally
geodesic submanifolds, it is in fact \emph{more restrictive}.  Indeed,
Proposition \ref{prop:2.1} shows that a doubly totally geodesic
submanifold is a totally geodesic submanifold of the underlying
Riemannian manifold $(M,g)$ satisfying the additional compatibility
condition \eqref{eq:DTG}.
Thus, for a fixed statistical manifold, the class of doubly totally
geodesic submanifolds is generally smaller than the class of totally
geodesic submanifolds of $(M,g)$.

This distinction is essential for the axiom of $r$-planes.  The
Riemannian part of the axiom forces $(M,g)$ to have constant sectional
curvature, while the additional $K$-invariance required by the
statistical structure, when imposed for every $r$-plane, forces
$K=0$.  Hence the apparent generalization from Riemannian to
statistical geometry actually leads to a \emph{stronger rigidity statement}.

\subsection{Extrinsic spheres}
Let us introduce the notion of extrinsic sphere.

\begin{definition}\label{def:Ex-sphere}
{\rm 
A doubly totally umbilic immersion 
$f:N\to M$ is said to be an 
\emph{extrinsic sphere} if both $H$ and $H^{*}$ are parallel, 
\textit{i.e.}, 
\[
{}^{\perp}\nabla H=0\quad \mbox{and}\quad {}^{\perp}\nabla^{*} H^{*}=0.
\]
}
\end{definition}

\subsection{Axioms}
Now we arrive at the stage to introduce the axiom 
of planes as well as the axiom of spheres for statistical manifolds.

\begin{definition}[Axiom of planes]
{\rm
A statistical manifold $(M,g,\nabla)$ is  
said to satisfy the \emph{axiom of $r$-planes} if for each point 
$p\in M$ and any $r$-dimensional
linear subspace $\Pi$ of the tangent space $T_{p}M$ of $M$ at $p$, 
there exists an $r$-dimensional doubly totally geodesic
submanifold $N$ of $M$ containing $p$ such that the tangent space of 
$N$ coincides with $\Pi$, 
where $r$ is a fixed integer so that $2\leq r<n$. 
}
\end{definition}

\begin{definition}[Axiom of umbilics]
{\rm
A statistical manifold $(M,g,\nabla)$ is  
said to satisfy the \emph{axiom of $r$-umbilics} if for each point 
$p\in M$ and any $r$-dimensional
linear subspace $\Pi$ of the tangent space $T_{p}M$ of $M$ at $p$, 
there exists an $r$-dimensional doubly totally umbilic submanifold 
$N$ of $M$ containing $p$ such that the tangent space of 
$N$ coincides with $\Pi$, 
where $r$ is a fixed integer so that $2\leq r<n$. 
}
\end{definition}

\begin{definition}[Axiom of spheres]
{\rm
A statistical manifold $(M,g,\nabla)$ is  
said to satisfy the \emph{axiom of $r$-spheres} if for each point 
$p\in M$ and any $r$-dimensional
linear subspace $\Pi$ of the tangent space $T_{p}M$ of $M$ at $p$, 
there exists an $r$-dimensional extrinsic sphere
$N$ of $M$ containing $p$ such that the tangent space of 
$N$ coincides with $\Pi$, 
where $r$ is a fixed integer so that $2\leq r<n$. 
}
\end{definition}

\subsection{Hypersurfaces}
Let us consider statistical hypersurfaces. 
For simplicity, we assume that $N$ is an oriented 
hypersurface in $(M,g,\nabla)$ with unit normal vector field $\nu$. 
Then we obtain \emph{scalar valued second fundamental forms}:
\[
\sigma(X,Y)=g(\mathrm{I\!I}(X,Y),\nu),\>\>
\sigma^{*}(X,Y)=g(\mathrm{I\!I}^{*}(X,Y),\nu),\>\>
\sigma^{g}(X,Y)=g(\mathrm{I\!I}^{g,h}(X,Y),\nu).
\]
Hence 
\[
\sigma=\sigma^{g}-\frac{1}{2}\kappa,
\quad 
\sigma^{*}=\sigma^{g}+\frac{1}{2}\kappa
\quad 
\kappa(X,Y)=g(K(f_{*}X,f_{*}Y),\nu).
\]
The \emph{mean curvature functions} $\mathcal{H}$, $\mathcal{H}^{*}$, $\mathcal{H}^{g}$ are introduced as
\[
\mathcal{H}=\frac{1}{n-1}\mathrm{tr}_{h}\sigma,
\quad 
\mathcal{H}^{*}=\frac{1}{n-1}\mathrm{tr}_{h}\sigma^{*},
\quad 
\mathcal{H}^{g}=\frac{1}{n-1}\mathrm{tr}_{h}\sigma^{g}.
\]
Next, we set
\[
A=A_{\nu},
\quad
A^{*}=A^{*}_{\nu},
\quad
A^{g}=A^{g}_{\nu},
\]
then we obtain
\[
g(AX,Y)=\sigma^{*}(X,Y),\>\>
g(A^{*}X,Y)=\sigma(X,Y),\>\>
g(A^{g}X,Y)=\sigma^{g}(X,Y).
\]

Moreover, we have
\begin{itemize}
\item $N$ is doubly totally geodesic if and only if $\sigma=\sigma^{*}=0$.
\item $N$ is doubly totally umbilical if and only if $\sigma=\mathcal{H}\,h$ and 
$\sigma^{*}=\mathcal{H}^{*}\,h$.
\end{itemize}

Kurose \cite{Kurose02} introduced the following notion:
\begin{definition}{\rm
A point $p$ of the statistical hypersurface $N\subset M$ is said to be
\begin{itemize}
\item 
\emph{tangential umbilical} if $\sigma=\mathcal{H}\,h$ at $p$.
\item
\emph{normally umbilical} if $\sigma^{*}=\mathcal{H}^{*}h$ at $p$.
\end{itemize}
}
\end{definition}
A statistical hypersurface $N$ is said to be 
\emph{totally tangential umbilic} [resp. \emph{totally normally umbilic}] if all points of $N$ are tangential umbilical 
[resp. normally umbilical].

Kurose proved the following results (see \cite[Proposition 2.1, Remark 2.2]{Kurose02}, 
\cite[Corollary 12]{Kurose99}).

\begin{proposition}[\cite{Kurose02}]
A conformal-projective change  
preserves both the tangentially umbilical
points and the normally umbilical points of any hypersurface.
\end{proposition}

\begin{proposition}[\cite{Kurose99}]
Let $(M,g,\nabla)$ be a Hessian $n$-manifold. Then for each point 
$p\in M$ and any $(n-1)$-dimensional
linear subspace $\Pi$ of the tangent space $T_{p}M$ of $M$ at $p$, 
there exists a totally tangentially umbilic hypersurface  
$N$ of $M$ containing $p$ such that the tangent space of 
$N$ coincides with $\Pi$.
\end{proposition}
As a result, we obtain:

\begin{corollary}[\cite{Kurose99}]
Let $(M,g,\nabla)$ be a conformally-projectively flat statistical $n$-manifold. Then for each point 
$p\in M$ and any $(n-1)$-dimensional
linear subspace $\Pi$ of the tangent space $T_{p}M$ of $M$ at $p$, 
there exists a totally tangentially umbilic hypersurface  
$N$ of $M$ containing $p$ such that the tangent space of 
$N$ coincides with $\Pi$.
\end{corollary}

Moreover he proved:
\begin{theorem}[\cite{Kurose02}]
Let $M$ be a simply connected manifold of dimension 
$n>2$. Then two statistical 
structures $(g,\nabla)$ and 
$(g^{\prime},\nabla^{\prime})$ are 
conformally-projectively equivalent if and only if they satisfy the
following two conditions{\rm:}
\begin{enumerate}
\item 
the skew-symmetric part $\mathrm{skew}\>\mathrm{Ric}$ of 
the Ricci tensor field of $(g,\nabla)$ coincides with 
the skew-symmetric part 
$\mathrm{skew}\>\mathrm{Ric}^{\prime}$ of 
the Ricci tensor field of $(g^{\prime},\nabla^{\prime})$.
\item The change $(g,\nabla)\to  (g^{\prime},\nabla^{\prime})$ 
preserves the tangentially umbilical points and the normally umbilical points
of an arbitrary hypersurface of $M$.
\end{enumerate}
\end{theorem}

Kurose posed the following question \cite{Kurose02}:
\begin{quotation}
\textit{However, we do not know whether the property characterizes the conformally-projectively flat statistical manifolds.}
\end{quotation}

Next, Kurose proved the following 
interesting result.
\begin{corollary}[\cite{Kurose02}]
Let $(g,\nabla)$ and $(g^{\prime},\nabla^{\prime})$ be two statistical structures on a manifold $M$ of dimension $n>2$. 
Suppose that the
change $(g,\nabla)\to (g^{\prime},\nabla^{\prime})$ preserves the tangentially umbilical points and the normally umbilical points of any
hypersurface of $M$. Then, $g^{\prime}$ is conformally equivalent to $g$, and there exist two one-forms $\gamma$ and $\delta$ on $M$ such that
\[
g(\nabla^{\prime}_{X}Y,Z)=
g(\nabla_{X}Y,Z)-\delta(Y)g(X,Z)-\delta(X)g(Y, Z) + \gamma(Z)g(X, Y).
\]
\end{corollary}
Let us denote the vector field metrically dual to $\gamma$ by $\gamma^{\#}$, 
then $\nabla^{\prime}$ is written as: 
\[
\nabla^{\prime}_{X}Y
=\nabla_{X}Y-\delta(Y)X-\delta(X)Y+g(X,Y)\gamma^{\#}.
\]
Compare with this formula with \eqref{eq:CP}.

\section{Axiom of planes}
In this section we determine statistical manifolds 
satisfying the axiom of planes.

Suppose that $(M,g,\nabla)$ satisfies the axiom of $r$-planes.
By Proposition \ref{prop:2.1}, 
every such submanifold is totally
geodesic with respect to the Riemannian metric $g$. Hence the
classical axiom of $r$-planes holds for the Riemannian manifold
$(M,g)$. In particular, by the classical theorem of Cartan,
$(M,g)$ has constant sectional curvature.

There is, however, an additional consequence coming from the
statistical structure.  At each point $p\in M$, we have
\begin{equation}
K_p(\Pi,\Pi)\subset\Pi
\qquad
\text{for every $r$-plane }\Pi\subset T_{p}M.
\label{eq:plane-K-invariant}
\end{equation}

We now record the elementary algebraic consequence of this condition.

\begin{lemma}
Let $(\mathbb{V},\langle\cdot,\cdot\rangle)$ 
be an inner product space of dimension $n\geq3$, and let
\[
K:\mathbb{V}\times \mathbb{V}\longrightarrow \mathbb{V}
\]
be a symmetric bilinear map satisfying 
\[
\langle K(X)Y,Z\rangle=\langle Y,K(X)Z\rangle
\]
for any $X,Y,Z\in \mathbb{V}$. Suppose that
\begin{equation}
K(\Pi,\Pi)\subset\Pi
\label{eq:plane-algebraic-condition}
\end{equation}
for every $r$-dimensional subspace $\Pi\subset V$, where $2\leq r<n$. 
Then $K=0$.
\end{lemma}

\begin{proof}
Fix $X\in \mathbb{V}$, $X\ne0$.  If $K(X)X$ were not parallel to $X$, then
there would exist an $r$-dimensional subspace $\Pi$ containing $X$
but not containing $K(X)X$.  This contradicts
\eqref{eq:plane-algebraic-condition}.  Hence
\begin{equation}\label{eq:plane-KXX-parallel}
K(X)X\parallel X
\qquad\text{for every }X\in \mathbb{V}.
\end{equation}
We next show that
\begin{equation}\label{eq:plane-KXY-zero}
K(X)Y=0
\qquad\text{whenever }X\perp Y.
\end{equation}
Let $X,Y$ be nonzero orthogonal vectors.  Since $r\geq2$, there
exists an $r$-dimensional subspace $\Pi$ containing
$\operatorname{span}{X,Y}$. 
By \eqref{eq:plane-algebraic-condition}, $K(X)Y\in\Pi$.

Let us introduce the cubic form 
\[
C(X,Y,Z)=\langle K(X)Y,Z\rangle, \quad X,Y,Z\in \mathbb{V}.
\]
Then $C$ is totally
symmetric and \eqref{eq:plane-KXX-parallel} holds, we have

\[
\langle K(X)Y,X\rangle
=
C(X,Y,X)
=C(X,X,Y)=
\langle K(X)X,Y\rangle
=0,
\]
and similarly
\[
\langle K(X)Y,Y\rangle 
=C(X,Y,Y)=C(Y,Y,X)
=\langle K(Y)Y,X\rangle=0.
\]
Thus $K(X)Y$ is orthogonal to both $X$ and $Y$.

Since the $r$-plane $\Pi$ containing $X$ and $Y$ can be chosen
arbitrarily, we have

\[
K(X)Y\in
\bigcap_{\substack{\Pi\supset\operatorname{span}\{X,Y\}\\
\dim\Pi=r}}\Pi
=
\operatorname{span}\{X,Y\}.
\]
Hence $K(X)Y$ belongs to $\operatorname{span}{X,Y}$ and is
orthogonal to both $X$ and $Y$.  Therefore $K(X)Y=0$.

Now let $X,Y$ be nonzero orthogonal vectors.  By
\eqref{eq:plane-KXY-zero},
\begin{equation}\label{eq:plane-K-sum}
K(X+Y)(X+Y)=K(X)X+K(Y)Y.
\end{equation}
By \eqref{eq:plane-KXX-parallel}, 
for every nonzero $X$ there is a real number $a(X)$ such that 
\[ 
K(X)X=a(X)\,X. 
\] 
Since $K(tX)(tX)=t^{2}K(X)X=t\,a(X)\,(tX)$, 
we have $a(tX)=t\,a(X)$ for $t\neq0$; 
in particular 
\begin{equation}\label{eq:plane-a-odd}
a(-X)=-a(X). 
\end{equation}
Now \eqref{eq:plane-K-sum} reads 
\[ 
a(X+Y)\,(X+Y)=a(X)\,X+a(Y)\,Y .
\]
Since $X$ and $Y$ are linearly independent, comparing coefficients gives 
$a(X)=a(X+Y)=a(Y)$. 
Thus 
\begin{equation}\label{eq:plane-a-orth} 
a(X)=a(Y)\qquad\text{whenever $X,Y$ are nonzero and orthogonal.} 
\end{equation} 
Let $X \neq 0$. Since $\dim\mathbb{V} \geq 3$, 
there is a nonzero vector $Y$ orthogonal to $X$. 
Then $Y$ is orthogonal to $-X$ as well, so 
\eqref{eq:plane-a-orth} applied to the pairs $(X,Y)$ and 
$(-X,Y)$ yields $a(-X)=a(Y)=a(X)$. Combined with \eqref{eq:plane-a-odd}, 
we obtain $a(X)=-a(X)$, \textit{i.e.}\ $a(X)=0$. 
Hence
\[
K(X)X=0 \qquad\text{for every }X\in \mathbb{V}. 
\]
Finally, polarization gives
\[
2K(X)Y
=
K(X+Y)(X+Y)-K(X)X-K(Y)Y=0.
\]
Thus $K=0$.
\end{proof}

We therefore obtain the following rigidity theorem (Theorem \ref{thm:Main1}).

\begin{theorem}
Let $(M,g,\nabla)$ be a statistical manifold of dimension $n>2$ 
satisfying the axiom
of $r$-planes for some $r$~$(2\leq r<n)$. 
Then $K=0$ and $(M,g)$ is of constant sectional curvature.  Thus
$(M,g,\nabla)$ is a space of constant curvature equipped with its
Levi--Civita connection.
\end{theorem}
\begin{proof}
The axiom of $r$-planes implies the classical Riemannian axiom of
$r$-planes, and hence $(M,g)$ is of constant sectional curvature. 
At every point $p\in M$, equation \eqref{eq:plane-K-invariant} holds
for every $r$-plane in $T_pM$.  The preceding lemma therefore gives
$K_p=0$. Since $p$ is arbitrary, $K=0$. 
\end{proof}

\begin{remark}
The preceding result exhibits a fundamental difference between the
classical axiom of $r$-planes and its statistical counterpart.
In the Riemannian setting the axiom is a characterization of
constant sectional curvature.  In the statistical setting, the
requirement that the $r$-planes be \emph{doubly} totally geodesic
imposes the additional condition $K(TN,TN)\subset TN$ 
for every prescribed tangent $r$-plane.  The abundance of such
submanifolds forces the skewness tensor to vanish identically.
Thus the statistical axiom of $r$-planes does not produce new
non-Riemannian examples.
\end{remark}

\section{The axiom of spheres}

We now consider the statistical analogue of the axiom of
$r$-spheres.  In contrast with the axiom of $r$-planes, the
corresponding rigidity phenomenon is genuinely statistical.

\
\subsection{The axiom of umbilics}

The first consequence of the axiom of $r$-umbilics 
is purely algebraic.  In fact, the
existence of a doubly totally umbilic submanifold tangent to every
$r$-plane already puts a strong restriction on the skewness operator $K$ of $M$.

Assume that $M$ satisfies the axiom of $r$-umbilics. 
Let $N\subset M$ be a doubly totally umbilic submanifold of $M$. 
From \eqref{eq:II} and
\eqref{eq:IIstar}, the doubly totally umbilic condition gives
\[
\{K(X)Y\}^{\perp}
=
h(X,Y)(H^*-H), \quad X,Y\in\varGamma(TN).
\]
In particular, if $X\perp Y$ at $p\in N$, then 
$K(X)Y\in T_pN$. 
Since the tangent $r$-plane can be chosen arbitrarily, we obtain
\[
X\perp Y
\quad\Longrightarrow\quad
K(X)Y\in\operatorname{span}\{X,Y\}.
\]
Hence we deduce that the 
cubic form $C$ of $M$ satisfies 
\[
C(X,Y,Z)=0
\]
whenever $X,Y,Z\in\varGamma(TM)$ are pairwise orthogonal.

We next record the resulting algebraic lemma.

\begin{lemma}\label{lem:3}
Let $(\mathbb{V},\langle\cdot,\cdot\rangle)$ 
be an inner product space of dimension $n>2$ and let
$C$ be a totally symmetric cubic form on $V$. 
If
\[
C(X,Y,Z)=0
\]
for every pairwise orthogonal triple $X,Y,Z$ of vectors, 
then there exists a
linear functional $\omega\in \mathbb{V}^{*}$ such that
\begin{equation}
C(X,Y,Z)
=
\omega(X)\langle Y,Z\rangle
+\omega(Y)\langle Z,X\rangle
+\omega(Z)\langle X,Y\rangle.
\label{eq:cubic-omega}
\end{equation}
\end{lemma}
This lemma will be proved in Appendix. Applying this lemma, we obtain:
\begin{proposition}\label{prop:7}
Let $(M,g,\nabla)$ be a statistical manifold 
of dimension $n>2$. If $M$ satisfies the axiom 
of $r$-umbilics for some $r$~$(2\leq r<n)$, then 
there exists a one-form $\omega$ such that
\begin{equation}\label{eq:K-omega}
K(X)Y
=
\omega(X)Y+\omega(Y)X+g(X,Y)W,
\end{equation}
where $W$ is a vector field metrically dual to $\omega$ with respect to $g$.
\end{proposition}
Taking the metric trace of the endomorphism field $K(X)$, we obtain
\[
\omega(X)=\frac{1}{n+2}\mathrm{tr}_{g}\,K(X)
\]
which ensures that $\omega$ is a 
\emph{smooth} one-form on $M$ inherited from the smoothness of $K$. 

Note that $\omega$ coincides with the 
\emph{first Koszul form} (or the \emph{Chebychev form}) up to a constant multiple, 
depending on the convention of the skewness operator $K$.

\subsection{Differential consequences}
Now let us assume that $M$ satisfies the axiom of $r$-spheres. 
For an extrinsic sphere $N$, we decompose $W$ as 
$W=W^\top+W^\perp$ along $N$. 
Since

\[
K(X)Y
=
\omega(X)Y+\omega(Y)X+g(X,Y)W,
\]
equations \eqref{eq:II} and
\eqref{eq:IIstar} give
\begin{equation}
H^*-H=W^{\perp}.
\label{eq:Hstar-H}
\end{equation}
Writing $H^{g}=(H+H^{*})/2$, we therefore have
\begin{equation}
H=H^{g}-\frac{1}{2}W^{\perp},
\qquad
H^*=H^{g}+\frac{1}{2}W^{\perp}.
\label{eq:H-decomposition}
\end{equation}

The covariant derivatives of the mean curvature 
vector fields are given by
\begin{equation}
{}^{\perp}\nabla_X H
=
{}^{\perp}\nabla_X^{g}H-\frac12\omega(X)H,
\label{eq:normal-nabla}
\end{equation}
and
\begin{equation}
{}^{\perp}\nabla_X^{*}H^{*}
=
{}^{\perp}\nabla_X^{g}H^{*}+\frac12\omega(X)H^{*}.
\label{eq:normal-nabla-star}
\end{equation}
Using the parallelness of $H$ and $H^*$, together with
\eqref{eq:H-decomposition}, yields
\begin{equation}
{}^{\perp}\nabla_X^{g}H^g
=
-\frac{1}{4}\omega(X)W^{\perp},
\label{eq:Hg-parallel}
\end{equation}
and
\begin{equation}
{}^{\perp}\nabla_X^{g}W^{\perp}
=
-\omega(X)H^{g}.
\label{eq:A-parallel}
\end{equation}

On the other hand, from \eqref{eq:IIsum}, we deduce that 

\[
\mathrm{I\!I}^{g,h}=h\otimes H^{g}.
\]

Thus the extrinsic sphere $N$ is totally umbilical submanifold 
of $(M,g)$. This fact implies that $(M,g,\nabla)$ satisfies 
the condition that:
\begin{quotation}
\textit{For each point 
$p\in (M,g)$ and any $r$-dimensional
linear subspace $\Pi$ of the tangent space $T_{p}M$ of $M$ at $p$, 
there exists an $r$-dimensional totally umbilic submanifold 
$N$ of $M$ containing $p$ such that the tangent space of 
$N$ coincides with $\Pi$.}
\end{quotation}
Note that, according to \cite[p.~489]{LN}, if $n>3$ and $3\le r<n$, $(M,g)$ is conformally flat.

\begin{proposition}\label{prop:8}
If a statistical manifold $(M,g,\nabla)$ satisfies the axiom 
of $r$-sphere for some $r$~$(2\le r <n)$, then 
\begin{enumerate}
\item the skewness operator $K$ has the form 
\eqref{eq:omega-form}. 
\item The one-form $\omega$ is closed and $W$ is a concircular vector field.
\end{enumerate}
\end{proposition}

\begin{proof}
We now extract a condition on $\omega$. 
Take an $r$-plane $\Pi\subset T_{p}M$ and corresponding 
extrinsic sphere $N$. Then we decompose $W$ as $W=W^{\top}+W^{\perp}$ along $N$ 
as before.
Then, for any $X\in\varGamma(TN)$, by metrical Gauss formula:
\[
(\nabla^{g}_{X}W^{\top})^{\perp}=\mathrm{I\!I}^{g,h}(X,W^{\top})
=h(X,W)H^{g}=\omega(X)H^g.
\]
Next, we have
\[
(\nabla^{g}_{X}W^{\perp})^{\perp}={}^{\perp}\nabla^{g}_{X}W^{\perp}=-\omega(X)H^g.
\]
Hence we get $(\nabla^{g}_{X}W)^{\perp}=0$. 
This argument implies that for any $p\in M$ and $X_p\in T_{p}M$,
\[
\nabla^{g}_{X_p}W\in\displaystyle\bigcap_{\substack{\Pi\ni X_p\\\dim\Pi=r}}\Pi=\mathbb R X_p,
\]
since $2\leq r <n$. Thus we obtain a pointwise formula
\[
\nabla^{g}_{X_p}W=\lambda(X_p)X_p.
\]
Let us take a non-zero vector $Y_p$ linearly independent of $X_p$,
then
\[
\nabla^{g}_{X_p+Y_p}W=\nabla^{g}_{X_p}W+\nabla^{g}_{Y_p}W=\lambda(X_p)X_p+\lambda(Y_p)Y_p.
\]
Since the left-hand side is
$\lambda(X_p+Y_p)(X_p+Y_p)$, linear independence of $X_p$ and $Y_p$
shows that $\lambda(X_p)=\lambda(Y_p)=\lambda(X_p+Y_p)$.
Thus the scalar is independent of the nonzero tangent vector,  
$\nabla^{g}W=\lambda\,\mathrm{Id}_p$ at $p$. Hence $d\omega=0$ at $p$. Since $p$ is arbitrary, 
we have $d\omega=0$ on whole $M$. Moreover, since the covariant derivative 
$\nabla^{g}W$ is smooth, the function $\lambda$ is also smooth. 
Moreover, we have 
\[
(\nabla^{g} \omega)(Y;X)=\lambda g(X,Y)=(\nabla^{g} \omega)(X;Y).
\]

Let us compute the curvature tensor field $R$.

First, by the closedness of $\omega$, 
symmetric property of $\nabla^{g}\omega$ and 
the concircularity $\nabla^{g}=\lambda\,\mathrm{Id}$, 
the formula \eqref{eq:D} implies 
$D=0$. Hence $(M,g,\nabla)$ is conjugate symmetric.
The commutator $Q(X,Y)=[K(X),K(Y)]$ is computed as
\eqref{eq:Q}. 
Hence, by Corollary \ref{cor:1.3.2}, 
$\mathrm{Ric}$ is given by
\eqref{eq:RicciFormula}.
Since $R=R^*$, $R$ is a curvature-like tensor field 
on the Riemannian manifold $(M,g)$. 
\end{proof}

Here we prove the following proposition.
\begin{proposition}\label{prop:9}
Let $(M,g,\nabla)$ be a statistical manifold 
of dimension $n>2$ satisfying the axiom 
of $r$-spheres where $2\leq r<n$, then 
for any $p\in M$ and an $r$-plane $\Pi\subset T_{p}M$ 
$\Pi$ is doubly curvature invariant, that is, $R(\Pi,\Pi)\Pi\subset
\Pi$ and $R^{*}(\Pi,\Pi)\Pi\subset
\Pi$ holds. 
\end{proposition}
\begin{proof}
Take an extrinsic sphere $N$ corresponding to $\Pi$. 
The covariant derivative of $\mathrm{I\!I}=h\otimes H$ is computed as
\begin{align*}
(\nabla_X\mathrm{I\!I})(Y,Z)
={}&{}^{\perp}\nabla_X\bigl(h(Y,Z)H\bigr)
-\mathrm{I\!I}({}^N\nabla_XY,Z)
-\mathrm{I\!I}(Y,{}^N\nabla_XZ)\\
={}&X(h(Y,Z))H+h(Y,Z){}^{\perp}\nabla_XH\\
&-h({}^N\nabla_XY,Z)H-h(Y,{}^N\nabla_XZ)H\\
={}&({}^N\nabla_Xh)(Y,Z)H
=C^N(X,Y,Z)H.
\end{align*}
Inserting this into the 
Codazzi equation
\[
(R(X,Y)Z)^{\perp}=(\nabla_{X}\mathrm{I\!I})(Y,Z)-(\nabla_{Y}\mathrm{I\!I})(X,Z),
\]
we obtain
\[
(R(X,Y)Z)^{\perp}=\{C^{N}(X,Y,Z)-C^{N}(Y,X,Z)\}H
=0.
\]
This formula implies $R(\Pi,\Pi)\Pi\subset \Pi$. 
Since $N$ also satisfies 
$\mathrm{I\!I}^{*}=h\otimes H^{*}$ and 
${}^{\perp}\nabla^{*}H^{*}=0$, we have 
$R^{*}(\Pi,\Pi)\Pi\subset \Pi$.
\end{proof}

\begin{lemma}\label{lem:6}
Let $\mathbb{V},\langle\cdot,\cdot\rangle$ 
be an inner product vector space of dimension $n>1$, and let
\[
R:\mathbb{V}\wedge\mathbb{V}\otimes \mathbb{V}\longrightarrow \mathbb{V}
\]
be a curvature-like tensor. Suppose that, for some integer $r$ satisfying 
$2\le r\le n-1$, one has $R(\Pi,\Pi)\Pi\subset \Pi$
for every $r$-plane \(\Pi\subset \mathbb{V}\). Then
\[
R(P,P)P\subset P
\]
for every $2$-plane 
$P\subset \mathbb{V}$.
\end{lemma}
\begin{proof}Let us denote by 
$\mathrm{Gr}_{j}(\mathbb{V})$ the Grassmannian manifold 
of $j$-planes in $\mathbb{V}$. 
Fix a $2$-plane $P\in\mathrm{Gr}_{2}(\mathbb{V})$. 
Since $r\le n-1$, there exist 
$r$-planes containing $P$. Let
\[
\mathrm{Gr}_{r}(\mathbb{V};P)
=
\{\Pi\in\mathrm{Gr}_{r}(\mathbb{V})\>|\>P\subset\Pi\}.
\]
For every \(\Pi\in\mathrm{Gr}_{r}(\mathbb{V};P)\), the hypothesis gives
\[
R(P,P)P\subset R(\Pi,\Pi)\Pi\subset\Pi.
\]
Hence
\[
R(P,P)P
\subset
\bigcap_{\Pi\in\mathrm{Gr}_{r}(\mathbb{V};P)}\Pi.
\]
It remains only to observe that
\[
\bigcap_{\Pi\in\mathrm{Gr}_{r}(\mathbb{V};P)}\Pi=P.
\]
Indeed, $P$ is contained in every member of 
$\mathrm{Gr}_{r}(\mathbb{V};P)$, so $P$ 
is contained in the intersection. Conversely, if 
$V\notin P$, then
\[
\dim(P+\mathbb RV)=3.
\]
Since $r\le n-1$, we can choose an $r$-dimensional subspace $\Pi$ such that
\[
P\subset\Pi,\qquad V\notin\Pi.
\]

Thus $V$ does not belong to the intersection. Therefore
\[
\bigcap_{\Pi\in\mathrm{Gr}_{r}(V;P)}\Pi=P.
\]
Consequently, $R(P,P)P\subset P$.
\end{proof}

\begin{lemma}\label{lem:7}
Let $(\mathbb{V},\langle\cdot,\cdot\rangle)$ 
be an inner product space of dimension $n>2$, and let
$R$ be a curvature-like tensor on $V$. Suppose that $R(P,P)P\subset P$ 
for every $2$-plane $P\subset V$. Then there exists a constant
$k\in\mathbb{R}$ such that
\[
R(X,Y)Z
=
k\bigl\{
\langle Y,Z\rangle X-\langle X,Z\rangle Y
\bigr\}
\]
for all $X,Y,Z\in \mathbb{V}$.
\end{lemma}

\begin{proof}
Let $X,Y$ be orthonormal vectors and put
\[
\mathcal{K}(X,Y)=\langle R(X,Y)Y,X\rangle .
\]
Since
\[
R(
\operatorname{span}\{X,Y\},
\operatorname{span}\{X,Y\})
\operatorname{span}\{X,Y\}
\subset
\operatorname{span}\{X,Y\},
\]
we have
\[
R(X,Y)X,\quad R(X,Y)Y
\in\operatorname{span}\{X,Y\}.
\]
The curvature symmetries imply
\[
\langle R(X,Y)X,X\rangle=0,
\qquad
\langle R(X,Y)Y,Y\rangle=0,
\]
and hence
\[
R(X,Y)X=-\mathcal{K}(X,Y)Y,
\qquad
R(X,Y)Y=\mathcal{K}(X,Y)X.
\label{eq:2.1n}
\]
Now let $X,Y,Z$ be pairwise orthonormal. We first show that
\[
R(X,Y)Z=0.
\label{eq:2.2n}
\]
Set
\[
S=R(X,Y)Z,
\qquad
T=R(X,Z)Y.
\]

We claim that
\[
S,T\perp\operatorname{span}\{X,Y,Z\}.
\label{eq:2.3}
\]
Indeed, by the curvature symmetries,
\[
\langle S,Z\rangle
=\langle R(X,Y)Z,Z\rangle=0.
\]
Furthermore,
\[
\begin{aligned}
\langle S,X\rangle
&=\langle R(X,Y)Z,X\rangle
=\langle  R(Z,X)X,Y\rangle
=0,
\end{aligned}
\]
where the last equality follows from
\[
R(Z,X)X=\mathcal{K}(Z,X)Z
\]
by the identities above. Similarly,
\[
\langle S,Y\rangle
=\langle R(X,Y)Z,Y\rangle
=\langle R(Z,Y)X,Y\rangle
=-\langle X,R(Z,Y)Y\rangle=0,
\]
since
\[
R(Z,Y)Y=\mathcal{K}(Z,Y)Z.
\]
Thus $S\perp\operatorname{span}\{X,Y,Z\}$. 
The same argument gives the assertion for $T$.

Put $U=(Y+Z)/\sqrt{2}$. Since
$\operatorname{span}\{X,U\}$
is a $2$-plane, the hypothesis gives
$R(X,U)U\in\operatorname{span}\{X,U\}$.

On the other hand,
\[
\begin{aligned}
R(X,U)U
&=
\frac{1}{2}R(X,Y+Z)(Y+Z)\\
&=
\frac12\{
R(X,Y)Y+R(X,Y)Z
+R(X,Z)Y+R(X,Z)Z
\}\\
&=
\frac{1}{2}\{\mathcal{K}(X,Y)+\mathcal{K}(X,Z)\}X
+\frac{1}{2}(S+T).
\end{aligned}
\]
The first term belongs to $\operatorname{span}\{X,U\}$, whereas
$S+T$ is orthogonal to $\operatorname{span}\{X,Y,Z\}$.
Hence
\begin{equation}
S+T=0.
\label{eq:2.4n}
\end{equation}

Next put $V=(X+Z)/\sqrt{2}$. 
Since $\operatorname{span}\{Y,V\}$
is a $2$-plane, $R(V,Y)V\in\operatorname{span}\{Y,V\}$. 
Expanding and using the identities above,
\[
R(V,Y)V
=
\frac{1}{2}\{
R(X,Y)X+R(X,Y)Z
+R(Z,Y)X+R(Z,Y)Z
\}.
\]
The first and last terms give
\[
R(X,Y)X=-\mathcal{K}(X,Y)Y,
\qquad
R(Z,Y)Z=-\mathcal{K}(Z,Y)Y.
\]
By the first Bianchi identity,
\[
R(Z,Y)X=S-T.
\]
Therefore
\[
R(V,Y)V
=
-\frac{1}{2}\{\mathcal{K}(X,Y)+\mathcal{K}(Z,Y)\}Y
+\frac{1}{2}(2S-T).
\]
Again, the first term belongs to $\operatorname{span}\{Y,V\}$,
while $2S-T$ is orthogonal to $\operatorname{span}\{X,Y,Z\}$.
Hence
\begin{equation}
2S-T=0.
\label{eq:2.5n}
\end{equation}
Together with \eqref{eq:2.4n}, this gives
$S=T=0$.
Therefore
\[
R(X,Y)Z=0
\]
for every pairwise orthonormal triple $X,Y,Z$.

We next show that the sectional curvature is independent of the
orthogonal direction. Let $X,Y,Z$ be pairwise orthonormal and put
$V=(X+Z)/\sqrt{2}$, again. 
Since $R(V,Y)Y\in\operatorname{span}\{V,Y\}$,
while the mixed terms vanish, we have
\[
\begin{aligned}
R(V,Y)Y
&=
\frac{1}{\sqrt{2}}
\{R(X,Y)Y+R(Z,Y)Y\}\\
&=
\frac{1}{\sqrt{2}}
\{K(X,Y)X+K(Z,Y)Z\}.
\end{aligned}
\]
Since the right-hand side belongs to
$\operatorname{span}\{V\}$, its $X$- and $Z$-components must be equal.
Thus
\[
\mathcal{K}(X,Y)=\mathcal{K}(Z,Y).
\]


For a fixed unit vector $Y$, consider the linear endomorphism 
$J_Y\colon (\mathbb{R}Y)^{\perp}\to (\mathbb{R}Y)^{\perp}$, $J_Y(X)=R(X,Y)Y$
(its image lies in $(\mathbb{R}Y)^{\perp}$ because $\langle R(X,Y)Y,Y\rangle=0$).
Since $R(X,Y)Y=\mathcal K(X,Y)X$ for every unit vector $X\perp Y$,
every nonzero vector of $(\mathbb{R}Y)^{\perp}$ is an eigenvector of $J_Y$.
If $X,Z\in (\mathbb{R}Y)^{\perp}$ are linearly independent with $J_YX=aX$,
$J_YZ=bZ$ and $J_Y(X+Z)=c(X+Z)$, then $aX+bZ=cX+cZ$, hence $a=b=c$.
Thus $J_Y=\kappa(Y)\,\mathrm{Id}$ for some $\kappa(Y)\in\mathbb{R}$, that is,
$\mathcal K(X,Y)=\kappa(Y)$ for every unit vector $X\perp Y$.

The symmetry of sectional curvature gives
$\kappa(X)=\mathcal K(Y,X)=\mathcal K(X,Y)=\kappa(Y)$
whenever $X\perp Y$. For arbitrary unit vectors $X$ and $U$,
choose a unit vector $Z$ perpendicular to both; this is possible
because $n>2$. Then
$\kappa(X)=\kappa(Z)=\kappa(U)$.
Hence $\kappa$ is constant on the unit sphere, and the sectional
curvature has one common value $k\in\mathbb{R}$ for every
orthonormal pair.

Consequently, for every orthonormal triple $X,Y,Z$,
\[
R(X,Y)X=-kY,
\qquad
R(X,Y)Y=kX,
\qquad
R(X,Y)Z=0.
\]
By polarization and multilinearity, it follows that
\[
R(X,Y)Z
=
k\bigl\{
\langle Y,Z\rangle X-\langle X,Z\rangle Y
\bigr\}
\]
for all $X,Y,Z\in \mathbb{V}$.
\end{proof}

\begin{lemma}\label{lem:8}
Let $(M,g,\nabla)$ be a statistical manifold of dimension $n \geq 3$. Suppose that
at every point $p\in M$,
\[
R_p=k(p)G_p,
\]
where
\[
G(X,Y)Z
=
g(Y,Z)X-g(X,Z)Y.
\]
Then $k$ is constant.
\end{lemma}

\begin{proof}
The covariant derivative of $G$ is given by:
\[
\begin{aligned}
(\nabla_XG)(Y,Z)U
&=
C(X,Z,U)Y-C(X,Y,U)Z.
\end{aligned}
\]
It follows from the total symmetry of $C$ that

\begin{align}\label{eq:3.1n}
&\quad (\nabla_XG)(Y,Z)U
+(\nabla_YG)(Z,X)U
+(\nabla_ZG)(X,Y)U\\
\nonumber
&=
\{C(X,Z,U)Y-C(X,Y,U)Z\}\\
\nonumber
&\quad
+\{C(Y,X,U)Z-C(Y,Z,U)X\}\\
\nonumber
&\quad
+\{C(Z,Y,U)X-C(Z,X,U)Y\}\\
\nonumber
&=0.
\end{align}

Since $R=kG$, the second Bianchi identity for $\nabla$ gives
\[
(\nabla_XR)(Y,Z)U
+(\nabla_YR)(Z,X)U
+(\nabla_ZR)(X,Y)U
=0.
\]
Using $R=kG$ and \eqref{eq:3.1n}, we obtain
\begin{equation}\label{eq:3.2n}
0
=
dk(X)G(Y,Z)U
+dk(Y)G(Z,X)U
+dk(Z)G(X,Y)U.
\end{equation}
Fix $p\in M$ and let $X\in T_pM$ be a nonzero vector. Since $n\geq3$,
we can choose a unit vector $Y\in T_pM$ and a nonzero vector $Z\in T_pM$ such
that $X,Y,Z$ are pairwise orthogonal. Putting $U=Y$ in
\eqref{eq:3.2n} and using
\begin{align*}
G(Y,Z)Y=&g(Z,Y)Y-g(Y,Y)Z=-Z,\quad
G(Z,X)Y=g(X,Y)Z-g(Z,Y)X=0,\\
G(X,Y)Y=&g(Y,Y)X-g(X,Y)Y=X,
\end{align*}
we obtain
\[
0=-dk(X)\,Z+dk(Z)\,X .
\]
Since $X$ and $Z$ are linearly independent, $dk(X)=0$. As $X\neq0$ was
arbitrary,
\[
dk=0.
\]
Therefore $k$ is constant on each connected component of $M$.
\end{proof}

From the preceding lemma, the statistical manifold $(M,g,\nabla)$ 
under consideration is of constant curvature.
Hence the Ricci tensor field 
$\operatorname{Ric}^g$ of $g$ is given by
\[
\operatorname{Ric}^g
=
(n-1)kg
-\frac{1}{4}
\left(
n|W|^2g+(n-2)\omega\otimes\omega
\right).
\]

We have therefore proved the following (see Theorem 
\ref{thm:Main2} in Introduction).

\begin{theorem}
Let $(M^n,g,\nabla)$, $n\geq 3$, be a statistical manifold
satisfying the axiom of $r$-spheres, where
$2\leq r\leq n-1$. Then 
$(M,g,\nabla)$ is of constant curvature{\rm:}
\[
R(X,Y)Z
=
k\{g(Y,Z)X-g(X,Z)Y\}
\]
for a constant $k$. The Ricci tensor field of $g$ is given by
\[
\operatorname{Ric}^g
=
(n-1)kg
-\frac14
\left(
n|W|^2g+(n-2)\omega\otimes\omega
\right).
\]
Moreover, $(M,g,\nabla)$ is a statistical space form.
\end{theorem}
\begin{proof}
By Propositions \ref{prop:7}, \ref{prop:8}, \ref{prop:9} 
and Lemmas \ref{lem:6}, \ref{lem:7} and \ref{lem:8}, 
we conclude that $(M,g,\nabla)$ is a statistical space form. 
\end{proof}

Now we arrive at the following theorem:
\begin{theorem}\label{thm:Main3}
Let $(M^n,g,\nabla)$, $n\ge3$, be a statistical manifold
satisfying the axiom of $r$-spheres, where
$2\leq r\leq n-1$. Then $(M,g,\nabla)$ is 
a statistical space form. Moreover 
it is locally 
conformally-projectively equivalent to a flat Riemannian manifold 
with trivial skewness operator.
\end{theorem}
\begin{proof}
Let us apply Lemma \ref{lem:basic} to a statistical manifold 
$(M,g,\nabla)$ satisfying the axiom of spheres for some $r$~$(2\le r<n)$, 
then $(M,g)$ is conformally flat. 
Then by Corollary \ref{cor:CPflat}, the result follows. 
\end{proof}

\begin{remark}[Relation with Kurose's conformal-projective geometry]\label{rem:Kurose}
Kurose introduced conformal-projective transformations of statistical structures and studied their interaction with tangentially and normally umbilical hypersurfaces. Our motivation is different: we start from the 
\emph{axiom of hyperspheres} (axiom of $(n-1)$-spheres) and derive the special form

\[
K(X)Y=\omega(X)Y+\omega(Y)X+g(X,Y)W, \quad \omega=g(W,\cdot).
\]
Thus the conformal-projective structure is not imposed a priori, but a conformal-projective transformation law naturally emerges from the sphere axiom.

For comparison, suppose that both statistical structures
$(g,\nabla)$ and $(g',\nabla')$ satisfy the axiom of $(n-1)$-spheres.
Under Kurose's conformal-projective transformation, by virtue of  
Proposition \ref{prop:divCP}, we obtain the transformation law 
\eqref{eq:g-omega-gauge}. 
Thus, when the sphere axiom is imposed on both sides of a conformal-projective transformation, 
Kurose's transformation data are constrained by the one-forms naturally determined by the two sphere axioms. 
The axiom of hyperspheres 
naturally separates Kurose's two transformation functions into a conformal factor \(\phi+\psi\) and a gauge factor \(\phi-\psi\).
\end{remark}

\section{Statistical manifolds admitting extrinsic spheres}
In this section, we investigate the converse statement of 
the axiom of spheres.

\subsection{Statistical space forms}
The axiom of spheres requires statistical manifolds 
to be statistical space forms. 
Here we prove the following converse statement.

\begin{theorem}\label{thm:A}
Let $(M^n,g,\nabla)$, $n\ge3$, be a statistical space form 
of constant curvature $k$. 
Then $(M,g,\nabla)$ satisfies the axiom of $r$-spheres for every $2\le r<n$.
\end{theorem}

\begin{proof}
We show that every submanifold $N\subset M$ of dimension $r\ge2$, 
which is totally umbilical with respect to $g$ is an extrinsic sphere 
of $(M,g,\nabla)$ in the sense of Definition \ref{def:Ex-sphere}. 

Let $N$ be an $r$-dimensional totally umbilical 
submanifold of the underlying 
Riemannian manifold $(M,g)$, $h$ the induced metric, 
$\mathrm{I\!I}^{g,h}=h\otimes H^g$ 
the metrical second fundamental form, and 
$W^\perp$ the normal part of $W$ along $N$.

\begin{enumerate}
\item \emph{Double umbilicity}: 
For $X,Y$ tangent to $N$, 
the divisibility condition (S2) gives $(K(X)Y)^\perp=h(X,Y)W^{\perp}$. By 
\eqref{eq:II} and \eqref{eq:IIstar}, we have
\[
\mathrm{I\!I}
=\mathrm{I\!I}^{g,h}-\tfrac{1}{2}h\otimes W^{\perp},
\quad 
\mathrm{I\!I}^{*}
=\mathrm{I\!I}^{g,h}+\tfrac{1}{2}h\otimes W^{\perp}.
\]
Since $\mathrm{I\!I}^{g,h}=h\otimes H^g$, 
we get
\[
\mathrm{I\!I}
=h\otimes H^g-\tfrac{1}{2}h\otimes W^{\perp}
=h\otimes\left(H^{g}-\tfrac{1}{2}W^{\perp}\right)
=h\otimes H.
\]
Here we used \eqref{eq:H-decomposition}.
Analogously we get 
$\mathrm{I\!I}^{*}=h\otimes H^{*}$. 
Hence $N$ is doubly totally umbilical.

\item \emph{The parallelism of the mean curvatures}: 
For $X$ tangent and $\xi$ normal, $K(X)\xi=\omega(X)\xi+\omega(\xi)X$, hence $(K(X)\xi)^\perp=\omega(X)\xi$. Therefore
\[
\perpn_X\xi=\perpn^g_X\xi-\tfrac12\omega(X)\xi,\qquad \perpn^*_X\xi=\perpn^g_X\xi+\tfrac12\omega(X)\xi .
\]
Taking the sum and the difference, the conditions $\perpn H=0=\perpn^*H^*$ are equivalent to the pair
\begin{equation}\label{eq:two}
\perpn^g_XH^g=-\tfrac14\omega(X)W^{\perp},\qquad \perpn^g_XW^{\perp}=-\omega(X)H^g\qquad(X\in TN).
\end{equation}
Let us prove the parallelism of both $H$ and $H^{*}$.

\begin{itemize}
\item The second equation of \eqref{eq:two}:

Write $W=W^\top+W^{\perp}$. By (S1), $\nag_XW=\lambda X$ is tangent to $N$. 
Taking the normal part and using the metrical Gauss formula, we obtain
\[
0=\mathrm{I\!I}^{g,h}(X,W^\top)+\perpn^{g}_{X}W^{\perp}=h(X,W^\top)H^g+\perpn^{g}_{X}W^{\perp}
=\omega(X)H^g+\perpn^{g}_{X}W^{\perp}.
\]

\item The first equation of \eqref{eq:two}: 

For $X,Y,Z$ tangent to $N$, the Codazzi equation of the $g$-umbilical submanifold $N$ reads
\[
(R^g(X,Y)Z)^\perp=h(Y,Z)\,\perpn^g_XH^g-h(X,Z)\,\perpn^g_YH^g .
\]
By Lemma~\ref{lem:basic}-(2), the left-hand side equals $h(Y,Z)(P^\sharp X)^\perp-h(X,Z)(P^\sharp Y)^\perp$. Since $r\ge2$, for $X\neq0$ we may choose a unit vector $Y=Z\in T_pN$ orthogonal to $X$; this gives $\perpn^g_XH^g=(P^\sharp X)^\perp$. By \eqref{eq:P},
\[
P^\sharp X=\big(\tfrac k2-\tfrac s8\big)X-\tfrac14\omega(X)W,
\qquad\text{so}\qquad
(P^\sharp X)^\perp=-\tfrac14\omega(X)W^{\perp}.
\]
\end{itemize}
Thus we proved that $N$ is an extrinsic sphere.
\item \emph{Existence}:

By Lemma~\ref{lem:basic}-(2), $g=e^{2u}g_0$ locally with $g_0$ flat. Total umbilicity is conformally invariant, and in a Euclidean chart the affine $r$-plane through $p$ tangent to a given $\Pi\subset T_pM$ is $g_0$-totally geodesic. Hence it is $g$-totally umbilical, and by the procedure above, it is an extrinsic sphere tangent to $\Pi$.
\end{enumerate}
\end{proof}
The preceding theorem implies the following important consequence.
\begin{corollary}\label{cor:iff}
For a statistical manifold of dimension $n\ge3$ the following are equivalent:
\begin{enumerate}[label=\textup{(\alph*)}]
\item it satisfies the axiom of $r$-spheres for some $2\le r<n$;
\item it satisfies the axiom of $r$-spheres for all $2\le r<n$;
\item it is a statistical space form.
\end{enumerate}
\end{corollary}

\section{Local structure theorem for statistical space forms}
Let us describe the local structure of statistical space forms.

\begin{lemma}\label{lem:dlambda}
Let $(M,g,\nabla)$ be a statistical space form of curvature $k$ with concircular 
vector field $W$ such that $\nabla^{g}W=\lambda\,\mathrm{Id}$, then 
\[
d\lambda=-\frac{1}{n-1}\Ric^g(W,\cdot)=-\big(k-\tfrac s2\big)\omega .
\]
In particular $(W,\lambda)$ satisfies a linear ODE along every curve. 
Hence on a connected $M$ either $W\equiv0$, or at every zero $p$ of 
$W$ one has $\lambda(p)\neq0$, and the zeros of $W$ are isolated.
\end{lemma}

\begin{proof}
From $\nag W=\lambda\Id$ one gets $R^g(X,Y)W=d\lambda(X)Y-d\lambda(Y)X$. 
Tracing in $X$ gives $\Ric^g(Y,W)=-(n-1)d\lambda(Y)$.

By Lemma \ref{lem:special-K}, $\Ric^{g}=\big((n-1)k-\tfrac{n}{4}s\big)g
-\tfrac{n-2}{4}\omega\otimes\omega$, so $\Ric^g(W,\cdot)=(n-1)(k-\tfrac{s}{2})\omega$.

Along a curve $\gamma$ we have $\nag_{\dot\gamma}W=\lambda\dot\gamma$ and $(\lambda\circ\gamma)^{\centerdot}=-\tfrac1{n-1}\Ric^g(W,\dot\gamma)$, where $\Ric^g$ is regarded as a fixed smooth tensor. This system is linear in $(W,\lambda)$, so if $W(p)=0$ and $\lambda(p)=0$ then $W\equiv0$.

Finally, if $W(p)=0$ and $\lambda(p)\neq0$, then $\nag W(p)=\lambda(p)\Id$ is nondegenerate, so $p$ is an isolated zero.
\end{proof}

\begin{theorem}\label{thm:B}
Let $(M^n,g,\nabla)$, $n\ge3$, be connected and satisfy the axiom of $r$-spheres for some $2\le r<n$. Then exactly one of the following holds.
\begin{enumerate}[label=\textup{(\roman*)}]
\item $C\equiv0$ and $(M,g)$ is a Riemannian space form of curvature $k$.
\item The zeros of $W$ are isolated, and near every point with $W\neq0$ there are coordinates in which
\begin{equation}\label{eq:model}
g=dt^2+\varphi(t)^2\hat g_c,\qquad \omega=\varphi(t)\,dt,\qquad 
W=\varphi(t)\,\partial_t,\qquad \lambda=\dot{\varphi}(t).
\end{equation}
Here $\hat{g}_{c}$ 
is a metric of constant curvature $c$ on an $(n-1)$-manifold, 
and $\varphi\neq0$ solves
\begin{equation}\label{eq:ode}
\ddot{\varphi}=-k\varphi+\tfrac{1}{2}\varphi^3,\qquad 
\dot{\varphi}^2=\tfrac{1}{4}\varphi^4-k\varphi^2+c.
\end{equation}
Near a zero $p$ of $W$, the same form holds on a 
punctured neighbourhood, with $t$ the distance from $p$, 
$\hat{g}_c=c^{-1}g_{\mathbb{S}^{n-1}}$, 
$c=\lambda(p)^2>0$, $\varphi(0)=0$ and
$\dot{\varphi}(0)=\lambda(p)$. Here, near the zero, we use the
signed radial warping function
$\varphi(t)=\operatorname{sgn}(\lambda(p))|W|$; the metric depends
only on $\varphi^2$.
\end{enumerate}
Conversely, let $\varphi$ be any solution of the first equation of \eqref{eq:ode}
on an interval on which $\varphi\neq0$, let
$c:=\dot{\varphi}^2+k\varphi^2-\tfrac14\varphi^4$ {\rm(}a constant{\rm)},
and let $(F,\hat{g}_c)$ be a 
$(n-1)$-dimensional Riemannian manifold of constant curvature $c$. 
Then the warped product $\mathbb{E}^1\times_{\varphi}F$ with metric \eqref{eq:model} together with 
the skewness\textup{(S2)} defines a statistical manifold of constant curvature $k$ which 
satisfies the axiom of $r$-spheres for all $2\le r<n$.

The numbers $k$ and $c=\lambda^2+k|W|^2-\tfrac14|W|^4$ are invariants of the structure. The pair $(|W|^2,\lambda)$ locates a point on the integral curve of the phase portrait of \eqref{eq:ode}.
\end{theorem}

\begin{proof}
By Corollary~\ref{cor:iff}, $M$ is a statistical space form.
If $W\equiv0$, we are in case (i). Otherwise the zeros are
isolated by Lemma~\ref{lem:dlambda}.

Since $d\omega=0$, locally there exists a function $\mu$ such that
$\omega=d\mu$. Thus $W=\mathrm{grad}_g\,\mu$ and
\[
\operatorname{Hess}\mu=\lambda g.
\]

\emph{Near a regular point.}
Let $p$ be a point with $W(p)\ne0$.
By Theorem \ref{thm:Tashiro}, there exist local coordinates
$(t,u_1,\ldots,u_{n-1})$ in which
\[
g=dt^2+\dot{\mu}(t)^2\hat{g},
\]
where $\hat g$ is independent of $t$.
Since $W=\mathrm{grad}_g\,\mu$, we have
\[
W=\dot{\mu}(t)\partial_t.
\]
Putting $\varphi=\dot{\mu}$, we obtain
\[
W=\varphi\partial_t,\qquad
\omega=\varphi\,dt,\qquad
\lambda=\dot{\varphi}.
\]
The identity
\[
d\lambda=-(k-\tfrac{1}{2}|W|^2)\omega
\]
then gives
\[
\ddot{\varphi}=-k\varphi+\tfrac{1}{2}\varphi^3.
\]

\emph{The fibre is a space form.}
Each level hypersurface is umbilical with principal curvature
$\dot{\varphi}/\varphi$.
For orthonormal $U,V$ tangent to a level hypersurface,
we have $\omega(U)=\omega(V)=0$, so by \eqref{eq:P},
\[
\sec^g(U\wedge V)=k-\tfrac14\varphi^2.
\]
The Gauss equation gives
\[
\sec^g(U\wedge V)
=\varphi^{-2}\widehat{\sec}(U\wedge V)
-(\dot{\varphi}/\varphi)^2.
\]
Consequently,
\[
\widehat{\sec}
=\dot{\varphi}^2+k\varphi^2-\tfrac{1}{4}\varphi^4.
\]
Since $\hat g$ is independent of $t$, this quantity is constant
on the fibre. Denoting it by $c$, we obtain the second equation
of \eqref{eq:ode}. This argument also works for $n=3$,
where the fibre is a surface, without appealing to Schur's lemma.

\emph{Near a zero.}
Let $p$ be a zero of $W$. By Lemma~\ref{lem:dlambda},
$\lambda(p)\ne0$. Hence
\[
d\mu(p)=0,\qquad
\operatorname{Hess}\mu|_p=\lambda(p)g_p,
\]
so $p$ is a nondegenerate critical point of $\mu$.
By Theorem \ref{thm:Tashiro}, 
there exist geodesic polar coordinates $(t,u_1,\ldots,u_{n-1})$
centred at $p$ such that
\[
g=dt^2+
\frac{\dot{\mu}(t)^2}{\lambda(p)^2}
g_{\mathbb{S}^{n-1}},
\qquad
\dot{\mu}(0)=0,\quad
\ddot{\mu}(0)=\lambda(p).
\]
Putting $\varphi(t)=\dot{\mu}(t)$, we obtain
\[
W=\varphi\partial_r,\qquad
\omega=\varphi\,dr,\qquad
\varphi(0)=0,\quad
\dot{\varphi}(0)=\lambda(p).
\]
Thus the fibre metric is
\[
\hat g_c=\lambda(p)^{-2}g_{\mathbb S^{n-1}},
\qquad c=\lambda(p)^2.
\]
The first equation of \eqref{eq:ode} holds on the punctured
neighbourhood by the regular-point argument, and extends to
the centre by continuity.

\emph{Converse.}
For the warped product \eqref{eq:model} one has $\nag(\varphi\partial_t)=\dot{\varphi}\,\Id$, so 
(S1) holds. It remains to show $R^g=\Rc(P)$ with $P$ as in \eqref{eq:P}; then $D=0$ and $R=R^g+\tfrac14Q=kG$.

Both $R^g$ and $\Rc(P)$ are algebraic curvature tensors invariant under the group $\mathrm{O}(n-1)$ fixing $\partial_t$. The space of such tensors is 
$2$-dimensional: $\wedge^2(\partial_t^\perp)$ and $\partial_t\wedge\partial_t^\perp$ are irreducible, inequivalent $\mathrm{O}(n-1)$-modules. Hence it suffices to compare the radial and tangential sectional curvatures:
\begin{align*}
-\ddot{\varphi}/\varphi &= k-\tfrac12\varphi^2 = P(\partial_t,\partial_t)+P(U,U),\\
(c-\dot{\varphi}^2)/\varphi^2 &= k-\tfrac14\varphi^2 = P(U,U)+P(V,V).
\end{align*}
Both hold by \eqref{eq:ode}. The axiom of spheres then follows from Theorem~\ref{thm:A}.
\end{proof}

\section{Solving the ODE}

Put $u=\varphi^2$. Then \eqref{eq:ode} becomes
\[
\dot{u}^2=u\,(u^2-4ku+4c),
\]
with roots $u=0$ and $u_\pm=2k\pm2\sqrt{k^2-c}$. With $u=4v+\tfrac43k$ one gets the ODE:
\[
\left(\frac{dv}{dt}\right)^2=4v^3-g_2v-g_3,
\]
hence
\[
\varphi(t)^2=4\wp(t-t_0;g_2,g_3)+\tfrac43k,\qquad g_2=\tfrac43k^2-c,\qquad g_3=\tfrac8{27}k^3-\tfrac13kc .
\]
Here $\wp$ is the Weierstrass $p$-function. Double roots occur exactly for $c=0$ and $c=k^2$; these cases are elementary.

\medskip
In the table below and in Section~9, completeness and incompleteness refer to the Riemannian metric $g$, not to the affine connection $\nabla$.

\begin{center}
\renewcommand{\arraystretch}{1.25}
\begin{tabular}{@{}lll@{}}
\hline
parameters & $\varphi(t)$ & remark\\
\hline
$c=k^2$, $k>0$, $a^2=2k$ & $a$ & cylinder; the only case with $\nag C=0$, $C\ne0$\\
 & $a\tanh(at/2)$ & complete on $\mathbb R^n$, asymptotic to the cylinder\\
 & $a\coth(at/2)$ & incomplete\\
$c=k^2$, $k<0$, $b^2=-2k$ & $b\tan(bt/2)$ & incomplete\\
$c=0$, $k>0$ & $2\sqrt k\sec(\sqrt k\,t)$ & incomplete\\
$c=0$, $k=0$ & $2/t$ & $\nabla$ flat (Hessian), incomplete\\
$c=0$, $k<0$ & $2\sqrt{-k}/\sinh(\sqrt{-k}\,t)$ & incomplete\\
\hline
\end{tabular}
\end{center}

\bigskip

\begin{example}[Cylinder]\label{ex:cyl}{\rm
Let $M=\mathbb R\times \mathbb{S}^{n-1}(\rho)$ with the product metric $g$, and put $\omega=\tfrac2\rho dt$. Then
\[
\nabla_XY=\nag_XY-\tfrac1\rho\big(dt(X)Y+dt(Y)X+g(X,Y)\partial_t\big)
\]
has constant curvature $k=2/\rho^2$. Here $K$ is $\nag$-parallel.

The slices $\{t_0\}\times \mathbb{S}^{n-1}$ are $g$-totally geodesic extrinsic spheres with 
$H=-\rho^{-1}\partial_t\neq0$. In particular they are not doubly totally geodesic, 
which is consistent with Theorem~\ref{thm:Main1}.

The product metric $g$ is complete, whereas $\nabla$ is not geodesically complete. Indeed,
$\nabla_{\partial_t}\partial_t=-3\rho^{-1}\partial_t$, so an axial $\nabla$-geodesic with affine parameter $s$ satisfies
$t''(s)-3\rho^{-1}(t'(s))^2=0$. If $t'(0)=v_0>0$, then
$t'(s)=v_0/(1-3v_0s/\rho)$, and $t(s)$ tends to infinity at the finite parameter $s=\rho/(3v_0)$.
}
\end{example}

\section{Global examples}

\begin{proposition}\label{prop:global}
Let $k>0$. Then{\rm:}
\begin{enumerate}[label=\textup{(\roman*)}]
\item For $c=k^2$, the solution $\varphi=a\tanh(at/2)$ defines a statistical structure on $\mathbb{R}^n$ whose Riemannian metric $g$ is complete
which satisfies the axiom of spheres and has $C\neq0$.
\item For $0<c<k^2$, the bounded branch $0\le u\le u_-$ gives a periodic odd solution $\varphi$ with zeros at $t=0,T$ and 
$\dot{\varphi}=\pm\sqrt c$ there. Then \eqref{eq:model} with $\hat g_c=c^{-1}g_{\mathbb{S}^{n-1}}$ defines a smooth statistical structure on 
$\mathbb{S}^n$ of constant curvature $k$ which satisfies the axiom of spheres, with $C\neq0$ and $W$ vanishing exactly at the two poles.
\end{enumerate}
\end{proposition}

\begin{proof}[Sketch]
The right-hand side of $\ddot{\varphi}=f(\varphi)$ is odd in $\varphi$. Hence a solution through $\varphi=0$ 
is odd about that time, and all its even derivatives vanish there. Together with $(\varphi/\sqrt c)^{\centerdot}=\pm1$ 
at the zeros, this is the standard smoothness criterion for $dt^2+(\varphi/\sqrt c)^2g_{S^{n-1}}$ at the poles. 
Moreover $\omega=d\mu$ with $\mu=\int\varphi\,dt$ even about each pole, so $\omega$ and $K$ are smooth.

For (ii), $u(u-u_-)(u-u_+)>0$ on $(0,u_-)$ with simple roots, so the motion is periodic. 
Constant curvature $k$ and the axiom of spheres hold on the dense set $W\neq0$, hence everywhere by continuity 
(the axiom is local, and Theorem~\ref{thm:A} applies on all of $M$).
\end{proof}

\begin{remark}
Where $\varphi\to\infty$ at finite $t$, the unit-speed $t$-lines have finite length while $|W|=|\varphi|\to\infty$. Hence 
the corresponding Riemannian metrics are incomplete.

We therefore expect that the connected examples with complete Riemannian metric $g$ with $C\not\equiv0$ are exactly: 
the cylinder of Example~\ref{ex:cyl} (and its quotients preserving $\omega$), the $\tanh$ example on $\mathbb{R}^n$, and the periodic examples 
on $\mathbb{S}^n$. 
A full proof requires checking that a Riemannian complete $M$ admits a global description by the warped product model \eqref{eq:model}, with smooth pole completions where necessary; we have not written this out.
\end{remark}

\section{Statistical space forms with parallel cubic forms}

In Riemannian geometry, Riemannian manifolds of 
constant sectional curvature are locally symmetric; in particular, 
simply connected Riemannian space forms are Riemannian symmetric spaces. 
In this section, we investigate whether or not statistical space forms can be locally statistically symmetric.

\begin{proposition}\label{prop:par}
Assume that $(M,g,\nabla)$ satisfies the axiom of spheres.
\begin{enumerate}[label=\textup{(\roman*)}]
\item If $C\not\equiv0$, then $\nag C=0$ if and only if
$M$ is locally the cylinder of Example~\ref{ex:cyl}.
\item If $\nabla C=0$, then $C\equiv0$.
\end{enumerate}
\end{proposition}

\begin{proof}
(i) Under (S1), $\nag C=0$ is equivalent to $\nag\omega=0$, i.e.\ $\lambda=\varphi'=0$. By \eqref{eq:ode} this gives $\varphi^2=2k$ and $c=k^2$.

(ii) We have
\[
(\nabla_XC)(Y,Z,U)=(\nag_XC)(Y,Z,U)+\frac{1}{2}\>
\underset{Y,Z,U}{\mathfrak{S}}\>\>
g\big(K(X)Y,K(Z)U\big),
\]
and under (S1), (S2) both terms are totally symmetric in $X,Y,Z,U$. Put $W=a\,e$ with $|e|=1$.
\begin{itemize}
\item Evaluating at $X=Y=Z=U=e$, where $K(e)e=3ae$, gives $3\lambda+\tfrac{27}2a^2=0$.
\item Evaluating at $X=Y=Z=U=v$ with $v\perp e$ unit, where $K(v)v=ae$, gives $3\lambda+\tfrac32a^2=0$.
\end{itemize}
Subtracting, $a=0$ at every point.
\end{proof}

According to Satoh \cite{Satoh2026}, a statistical manifold $(M,g,\nabla)$ is \emph{locally statistical symmetric} if 
and only if it satisfies $\nabla^{g}R^{g}=0$ and $\nabla^{g}C=0$. 
Moreover, a statistical manifold $(M,g,\nabla)$ is a \emph{statistical symmetric space} if 
$(M,g)$ is a Riemannian symmetric space and satisfies $\nabla^{g}C=0$.

\begin{proposition}\label{prop:statistical-symmetric-space-forms}
Let $(M,g,\nabla)$ be a connected statistical space form
of dimension $n\geq 3$ and constant statistical curvature $k$.
Suppose that $(M,g,\nabla)$ is a locally statistical symmetric space.
Then one of the following two cases occurs.

\begin{enumerate}
\item[(i)]
The cubic form vanishes identically:
\[
C=0.
\]
In this case, $(M,g)$ is a Riemannian space form of
constant sectional curvature $k$.

\item[(ii)]
The constant $k$ is positive, and $(M,g)$ is locally
isometric to a Riemannian product
\[
I\times N^{n-1}(k/2),
\]
where $I$ is an interval and $N^{n-1}(k/2)$ is a
Riemannian space form of constant sectional curvature
$k/2$.
Moreover, with respect to a suitable local coordinate
$t$ on $I$, the cubic form is given by
\[
C(X,Y,Z)
=
a\bigl\{
dt(X)g(Y,Z)+dt(Y)g(X,Z)+dt(Z)g(X,Y)
\bigr\},
\]
where $a$ is a nonzero constant satisfying
\[
a^2=2k.
\]
\end{enumerate}

Conversely, each of the above local models defines a
statistical symmetric space form.
\end{proposition}

\begin{proof}
By the defining condition of a statistical space form,
the cubic form is expressed as
\[
C(X,Y,Z)
=
\omega(X)g(Y,Z)+\omega(Y)g(X,Z)
+\omega(Z)g(X,Y),
\]
where $\omega=g(W,\cdot)$ and
\[
\nabla^g_XW=\lambda X.
\]
Since $\nabla^g g=0$, the condition $\nabla^g C=0$
is equivalent to $\nabla^g\omega=0$.
Consequently,
\[
\nabla^g W=0.
\]
In particular, $\lambda=0$.

Since $M$ is connected, either $W$ vanishes identically
or it is nowhere vanishing.

If $W\equiv0$, then $C=0$, and assertion (i) follows
from Theorem~\ref{thm:B}.

Suppose now that $W$ is nowhere vanishing.
By Theorem~\ref{thm:B}, around each point of $M$ we have
a local warped product representation
\[
g=dt^2+\varphi(t)^2\hat g_c,\qquad
W=\varphi(t)\partial_t,
\]
where $\hat g_c$ has constant sectional curvature $c$,
and $\varphi$ satisfies
\[
\ddot\varphi=-k\varphi+\frac12\varphi^3,
\qquad
\dot\varphi^2
=\frac14\varphi^4-k\varphi^2+c.
\]
Since $W$ is parallel, $\varphi$ is constant.
Thus the first equation gives
\[
\varphi^2=2k,
\]
so that $k>0$. Substitution into the second equation
yields
\[
c=k^2.
\]
The metric on the fiber in the warped product is
$\varphi^2\hat g_c$. Its sectional curvature is therefore
\[
\frac{c}{\varphi^2}=\frac{k}{2}.
\]
Writing $a=\varphi$, we obtain
\[
a^2=2k,\qquad
g=dt^2+g_{N^{n-1}(k/2)},\qquad
W=a\partial_t.
\]
It follows that $\omega=a\,dt$, which gives the
expression for $C$ in (ii).

Conversely, in case (i) the statistical structure is
the trivial one induced by the Levi-Civita connection
of a Riemannian space form. In case (ii), the product
metric is locally symmetric and $dt$ is parallel.
Hence $\nabla^g C=0$. Moreover, the constant function
$\varphi=a$, with $a^2=2k$, satisfies both equations
above with $c=k^2$. The converse part of
Theorem~\ref{thm:B} therefore shows that the resulting
statistical structure is a statistical space form.
This completes the proof.
\end{proof}

\begin{corollary}\label{cor:complete-statistical-symmetric-space-forms}
Let $(M,g,\nabla)$ be a complete and simply connected
statistical space form of dimension $n\geq 3$.
Suppose that $(M,g,\nabla)$ is a statistical symmetric
space. Then one of the following holds.

\begin{enumerate}
\item[(i)]
$C=0$, and $(M,g)$ is isometric to one of the
simply connected Riemannian space forms of
constant sectional curvature $k$.

\item[(ii)]
$k>0$, and $(M,g)$ is isometric to the Riemannian
product
\[
\mathbb{R}\times
\mathbb{S}^{n-1}\bigl(\sqrt{2/k}\bigr),
\]
where $\mathbb{S}^{n-1}(\sqrt{2/k})$ denotes the
round sphere of radius $\sqrt{2/k}$.
Moreover, with respect to the standard coordinate
$t$ on $\mathbb{R}$, the cubic form is given by
\[
C(X,Y,Z)
=a\bigl\{
dt(X)g(Y,Z)+dt(Y)g(X,Z)
+dt(Z)g(X,Y)
\bigr\},
\]
where $a=\pm\sqrt{2k}$.
\end{enumerate}
\end{corollary}

\begin{proof}
The assertion follows from
Proposition~\ref{prop:statistical-symmetric-space-forms}.
In case {\rm (i)}, completeness and simple connectivity
give the standard simply connected Riemannian space
form of curvature $k$.

In case {\rm (ii)}, the vector field $W$ is parallel
and nowhere vanishing. By the de Rham decomposition
theorem, $(M,g)$ splits isometrically as
\[
(M,g)=\mathbb{R}\times (N,g_N),
\]
where $W=a\partial_t$ and $a^2=2k$.
The manifold $(N,g_N)$ is complete, simply connected,
and has constant sectional curvature $k/2$.
Since $k>0$, it is isometric to the round sphere
of radius $\sqrt{2/k}$.
The expression for $C$ follows from
$\omega=a\,dt$.
\end{proof}

\section{Concluding remarks}
\subsection{Axiom of planes}
The primary objective of this study was to establish a purely differential 
geometric characterization of statistical manifolds of constant curvature. 
By introducing the axioms of planes and spheres into the statistical framework, 
we sought to determine whether the structure $(M, g, C)$ could sustain 
the same degree of geometric isotropy~--manifested as an abundance of 
symmetric submanifolds--~found in Riemannian space forms.

However, our investigation has led to a consistently rigid, 
and perhaps sobering, conclusion: the existence of 
doubly totally geodesic submanifolds for every tangent plane 
at every point necessitates the complete vanishing of the cubic form $C$. 
Instead of providing a characterization of a 
non-trivial statistical manifold of constant curvature, 
the axiom of planes is therefore too rigid to produce non-Riemannian 
statistical manifolds of constant curvature.

Why did this classical axiom yield such a seemingly disappointing result~? 
A possible answer emerges when we consider the fundamental nature of 
geometric symmetry and its inherent scarcity. 
In this context, one is reminded of the insightful remark by 
Michael Spivak \cite{Spivak}:
\begin{quote}
\texttt{It seems rather clear that if one takes a Riemannian manifold $(N, \langle , \rangle)$ 
"at random", 
then it will not have any totally geodesic submanifolds of dimension $>1$. 
But I must admit that I don't know of any specific example of such a manifold.}
\end{quote}
Inspired by this remark, Tsukada \cite{Tsukada} posed a definitive challenge: 
\begin{quotation}
\emph{to prove the non-existence of such submanifolds for a generic metric and to construct an explicit example of a manifold devoid of them}. 
\end{quotation}
In the spirit of these observations, the existence of a rich family of totally geodesic submanifolds is a \emph{miracle} reserved only for the most rigid Riemannian spaces. Our results demonstrate that this miracle is so fragile that it cannot even tolerate the introduction of a non-trivial skewness $C$. For the axiom of planes considered here, deforming the Levi-Civita
connection while retaining the prescribed family of doubly totally
geodesic submanifolds forces the cubic form to vanish. 

The fact that we could not \emph{capture} a non-trivial statistical manifold of constant curvature 
through the axiom of planes suggests that the true geometric essence of such spaces must lie elsewhere—perhaps in symmetries that do not require such a high degree of extrinsic rigidity. The search for alternative characterizations remains an open and intriguing challenge. We leave this quest to future research, with the hope that the boundary established by our rigidity theorems will serve as a definitive guidepost for what is yet to be discovered.

\subsection{Axiom of spheres}

The axiom of spheres characterizes the statistical space forms defined in this paper, with the classical Riemannian space forms occurring precisely when $C\equiv0$. The essential conditions are constant curvature of the statistical connection and divisibility of the cubic form by the metric. The latter determines the one-form $\omega$ and its metric dual $W$ uniquely, while the constant-curvature condition forces $W$ to be concircular. This leads to the local warped product description of Theorem~\ref{thm:B} and to nontrivial examples such as the cylinder of Example~\ref{ex:cyl}. Thus, although the sphere axiom imposes strong restrictions, it allows nonzero cubic forms and does not force the Riemannian metric to have constant sectional curvature.

Conceptually, a statistical manifold $(M,g,C)$ is constructed by equipping a Riemannian manifold $(M,g)$ with a 
cubic form $C$. While it is often perceived at first glance as a natural generalization or 
liberation from Riemannian geometry, our investigation reveals a rather subtle truth: when 
combined with classical geometric axioms, the statistical structure acts as a severe structural 
constraint on the ambient space. 
Indeed, the analysis throughout this paper demonstrates that 
dualistic extrinsic notions--such as being doubly totally geodesic or doubly totally umbilical--demand a 
far higher degree of geometric alignment, thereby placing much stronger restrictions on the submanifolds 
than their classical Riemannian counterparts.

\section{Discussion: On the geometric significance of submanifold conditions in statistical geometry}

The introduction of submanifold conditions analogous to those in Riemannian geometry provides a natural starting point for the study of submanifolds in statistical manifolds. However, the formal extension of a Riemannian notion does not by itself guarantee that the resulting theory captures genuinely new geometric features arising from the statistical structure.

In particular, it is important to examine whether the imposed conditions lead to nontrivial restrictions on the cubic form, and whether the resulting geometry retains genuinely statistical information. A condition may, in some cases, force the cubic form to vanish, thereby reducing the ambient statistical structure to a Riemannian one. In other cases, it may restrict the cubic form to a special algebraic type, leaving room for nontrivial statistical geometry.

The contrast between the axiom of planes and the axiom of spheres established in this paper illustrates these possibilities. It suggests that, in developing a submanifold theory of statistical manifolds, one should distinguish between the formal extension of familiar Riemannian notions and the identification of geometric phenomena that essentially depend on the statistical structure.

The present investigation was initially motivated by our uneasiness about the notion of constant-curvature statistical manifolds. The results obtained here have led us to a broader question concerning the development of statistical geometry itself. 
\begin{quotation}
\textit{
Rather than extending Riemannian geometry to statistical manifolds, we should ask what geometry the statistical structure itself gives rise to.}
\end{quotation}

\section{Further problems}
Statistical manifolds equipped with additional 
structures have attracted significant attention 
from differential geometers. 
In particular, statistical manifolds endowed with 
almost complex structures or almost contact structures 
have been extensively studied 
(see \textit{e.g.}, \cite{FHOSS,I,Kurose04,Takano1,Takano2,Takano3}).

In this section, we briefly recall some axioms of 
planes and spheres considered in the context of 
almost Hermitian manifolds as well as almost contact manifolds.

Mogi and Yano \cite{YM} introduced the axiom of 
holomorphic planes for K{\"a}hler manifolds and 
characterized K{\"a}hler manifolds of constant 
holomorphic sectional curvature using this axiom (\textit{cf.} Nomizu \cite{Nomizu73}). 
Chen and Ogiue \cite{CO} subsequently investigated 
the axiom of totally real planes.

Regarding the axiom of spheres in K{\"a}hler manifolds, 
Goldberg \cite{Goldberg} introduced the axiom of holomorphic $2$-spheres. 
On the other hand, Harada investigated the axiom of totally real $2$-spheres \cite{Harada} 
(see also Yamaguchi, Kon \cite{YK}). 
Chen and Ogiue \cite{CO2} introduced the axiom of coholomorphic $3$-spheres and 
characterized flat K{\"a}hler manifold by that axiom. Yamaguchi \cite{Yamaguchi} 
investigated the axiom of coholomorphic $3$-spheres 
in nearly K{\"a}hler manifolds.

\medskip

\begin{problem}
Study the axioms of holomorphic planes, totally real planes, holomorphic spheres, 
and totally real spheres in holomorphic statistical manifolds or K{\"a}hler-like statistical manifolds.
\end{problem}

Analogously to the results in \cite{Harada}, 
Harada investigated these axioms within the framework of Sasakian manifolds \cite{Harada2}. 
Furthermore, Yano and Kon introduced the notion of the $P$-axiom 
for Sasakian manifolds and characterized Sasakian space forms by means of this axiom \cite{YaKo}.
Concerning on extrinsic spheres in K{\"a}hler manifolds and 
Sasakian manifolds, see \cite{Chen,Yamaguchi-SUT}.

\appendix

\section{Proofs of Lemma \ref{lem:3}}

\begin{proof}[Proof (Coordinate-based approach)]
Fix an orthonormal basis $\{E_1,E_2\ldots,E_n\}$ of $\mathbb{V}$. 
Because $n>2$, we can always choose three distinct indices. Let us write
\[
C_{ijk}:=C(E_i,E_j,E_k).
\]
\textbf{Step 1: Determine the mixed components.}\\
Since $C$ is totally symmetric and vanishes on every pairwise orthogonal triple, we immediately have $C_{ijk}=0$ if $i,j,k$ are pairwise distinct. 
Next, consider the pairwise orthogonal vectors
\[
X=\frac{E_i+E_j}{\sqrt{2}},
\qquad
y=\frac{E_i-E_j}{\sqrt{2}},
\qquad
Z=E_k.
\]
By assumption, $C(X,Y,Z)=0$. Expanding this by multilinearity yields
\[
0=C(X,Y,Z)
=\frac{1}{2}\bigl(C_{iik}-C_{jjk}\bigr),
\]
which implies 
$C_{iik}=C_{jjk}$ for any $i,j \neq k$. 
Therefore, we can unambiguously define a sequence of scalars $\omega_k$ by
\[
\omega_k := C_{iik} \qquad (i \neq k),
\]
and we define a linear functional $\omega \in \mathbb{V}^*$ such that $\omega(E_k) = \omega_k$.

\textbf{Step 2: Determine the diagonal components.}\\
Let $i,j,k$ be pairwise distinct. Consider the pairwise orthogonal vectors
\[
X=\frac{E_i+E_j+E_k}{\sqrt{3}},
\qquad
Y=\frac{E_i-E_j}{\sqrt{2}},
\qquad
Z=\frac{E_i+E_j-2E_k}{\sqrt{6}}.
\]
The condition $C(X,Y,Z)=0$ gives
\begin{equation}\label{eq:A}
C_{iii}-C_{jjj}=3(\omega_i-\omega_j).
\end{equation}
Furthermore, choosing another pairwise orthogonal triple
\[
X=\frac{E_i+E_j}{\sqrt{2}},
\qquad
Y=\frac{E_i-E_j+2E_k}{\sqrt{6}},
\qquad
Z=\frac{E_i-E_j-E_k}{\sqrt{3}},
\]
the condition $C(X,Y,Z)=0$ yields
\begin{equation}\label{eq:B}
C_{iii}+C_{jjj}=3(\omega_i+\omega_j).
\end{equation}
Adding \eqref{eq:A} and \eqref{eq:B} yields $C_{iii} = 3\omega_i = 3\omega(E_i)$. 
Thus, the components of $C$ exactly match those of the cubic form $\widetilde{C}(X,Y,Z) = 
\omega(X)\langle Y,Z\rangle + \omega(Y)\langle Z,X\rangle + \omega(Z)\langle X,Y\rangle$ on the basis, which completes the proof.
\end{proof}

\vspace{1em}

\begin{proof}[Proof (Coordinate-free approach)]
\textbf{Step 1: Evaluation on the orthogonal complement.}\\
Fix an arbitrary vector $X \in \mathbb{V}$ and consider the symmetric bilinear form 
$B_X(Y,Z) := C(X, Y, Z)$ defined on the orthogonal complement $(\mathbb{R}X)^\perp$. 
By assumption, for any orthogonal $Y, Z \in X^\perp$, the triple $X, Y, Z$ is mutually orthogonal, yielding $B_X(Y, Z) = 0$ 
for all orthogonal $Y,Z$. 

Since $\dim\mathbb{V}=n>2$, we have $\dim(\mathbb{R}X)^\perp=n-1\ge 2$. 
A symmetric bilinear form on a space of dimension $\ge 2$ 
whose off-diagonal entries vanish must be a scalar multiple of the inner product. 
Thus, there exists a unique scalar $\omega(X)$ such that
\begin{equation}\label{eq:cf1}
C(X, Y, Z) = \omega(X)\langle Y, Z \rangle, \qquad \forall Y, Z \in (\mathbb{R}X)^\perp.
\end{equation}
To see that the mapping $X \mapsto \omega(X)$ is linear, 
let $X_1, X_2 \in \mathbb{V}$. Because $n>2$, 
the intersection $(\mathbb{R}X_1)^\perp \cap (\mathbb{R}X_2)^\perp$ 
has codimension at most 2, hence dimension at least 1. 
We can choose a non-zero vector $Y \in (\mathbb{R}X_1)^\perp \cap (\mathbb{R}X_2)^\perp$. 
For any scalars $c_1, c_2$, the vector $Y$ is also orthogonal to 
$c_1X_1 + c_2X_2$. Applying \eqref{eq:cf1} and the linearity of $C$ in the first argument, we have
\begin{align*}
\omega(c_1 X_1 + c_2 X_2)\|Y\|^2 &= C(c_1 X_1 + c_2 X_2, Y, Y) \\
&= c_1 C(X_1, Y, Y) + c_2 C(X_2, Y, Y) \\
&= \big(c_1\omega(X_1) + c_2\omega(X_2)\big)\|Y\|^2.
\end{align*}
Dividing by $\|Y\|^2 \neq 0$ confirms that $\omega \in \mathbb{V}^*$ is a linear functional.

\textbf{Step 2: Determination of the diagonal elements $C(X,X,X)$.}\\
Let $X$ and $U$ be any orthogonal unit vectors in $\mathbb{V}$. The vectors 
$V=(X+U)/\sqrt{2}$ and $V^{\prime}=(X-U)/\sqrt{2}$ are also orthogonal unit vectors. 
Applying \eqref{eq:cf1} to $V$ and $V^{\prime}\in W^\perp$, we obtain
\[
C(V,V^{\prime},V^{\prime}) = \omega(V)\|V^{\prime}\|^2 = \omega(V) = \frac{1}{\sqrt{2}}\big(\omega(X) + \omega(U)\big).
\]
On the other hand, expanding $C(V,V^{\prime},V^{\prime})$ by multilinearity and symmetry, and noting that 
$C(X,X,U) = \omega(U)\|X\|^2 = \omega(U)$ (since $U \in (\mathbb{R}X)^{\perp}$), we get
\begin{align*}
C(V,V^{\prime},V^{\prime})&= \frac{1}{2\sqrt{2}} C(X+U, X-U, X-U) \\
&= \frac{1}{2\sqrt{2}} \big[ C(X,X,X) + C(U,U,U) - \omega(X) - \omega(U) \big].
\end{align*}
Equating the two expressions and rearranging gives
\[
C(X,X,X) - 3\omega(X) = - \big( C(U,U,U) - 3\omega(U) \big).
\]
Define $f(X) := C(X,X,X) - 3\omega(X)$. 
We have shown that $f(X) = -f(U)$ for any orthogonal unit vectors. Because $n > 2$, 
there exists a third unit vector $V^{\prime\prime}$ orthogonal to both $X$ and $U$. This forces the chain of equalities
\[
f(X) = -f(U) = f(V^{\prime\prime}) = -f(X),
\]
which implies $2f(X) = 0$, so $f(X) = 0$. By homogeneity, $C(X,X,X) = 3\omega(X)\|X\|^2$ holds for all $X \in \mathbb{V}$.

\textbf{Step 3: Extension to the entire space.}\\
Define the difference tensor
\[
\mathcal{D}(X,Y,Z) := C(X,Y,Z) - \big( \omega(X)\langle Y,Z \rangle + \omega(Y)\langle Z,X \rangle + \omega(Z)\langle X,Y \rangle \big).
\]
For arbitrary $X, Y, Z \in \mathbb{V}$, decompose $Y$ and $Z$ relative to $X$ as $Y = aX + U$ and $Z = bX + V$, where $U, V \in (\mathbb{R}X)^\perp$. 
Expanding $\mathcal{D}(X,Y,Z)$ by multilinearity gives
\[
\mathcal{D}(X,Y,Z) = ab \mathcal{D}(X,X,X) + a \mathcal{D}(X,X,V) + b \mathcal{D}(X,U,X) + \mathcal{D}(X,U,V).
\]
From Step 2, $\mathcal{D}(X,X,X) = 0$. From Step 1, $\mathcal{D}(X,U,V) = 0$. Furthermore, 
\[
\mathcal{D}(X,X,V) = C(X,X,V) - \big(0 + 0 + \omega(V)\|X\|^2\big) = \omega(V)\|X\|^2 - \omega(V)\|X\|^2 = 0.
\]
Thus, all terms vanish, yielding $\mathcal{D}(X,Y,Z) = 0$ for all $X,Y,Z \in \mathbb{V}$.
\end{proof}

Kurose obtained the following lemma.

\begin{lemma}[\cite{Kurose02}]
Let $C$ be a tensor of type $(0,3)$ on an inner product space 
$(\mathbb{V},\langle\cdot,\cdot\rangle)$ of dimension $n>2$. 
Suppose that  $C$ satisfies $C(X, Y, Z) =0$ if one of $X$, $Y$ and $Z$ is orthogonal to the remaining two vectors.
Then we have $C= 0$.
\end{lemma}
The orthogonality condition in Lemma \ref{lem:3} 
arising from our axiom of spheres is weaker than Kurose's: 
it only requires $C(X,Y,Z)=0$ when $X,Y,Z$ are pairwise orthogonal. 
Thus Kurose's lemma does not apply directly to our argument. In fact, the weaker condition is precisely what allows the nontrivial form
\[
C(X,Y,Z)
=
\omega(X)g(Y,Z)
+\omega(Y)g(Z,X)
+\omega(Z)g(X,Y)
\]
to remain.

\section{Another Approach: Tervalent Submanifolds}
There are several equivalent formulations of a statistical manifold.
In this appendix, we reconsider the notion of submanifolds from
Lauritzen's original formulation \cite{Lauritzen}, in which a
statistical manifold is described by a Riemannian metric and a
totally symmetric cubic form. This viewpoint leads to two natural
notions of submanifolds. The first is obtained by restricting the
metric and cubic form to the immersed manifold. The second imposes
an additional invariance condition on the tangent bundle under the
skewness operator. We distinguish these notions and compare their
implications for the doubly totally geodesic condition.

\subsection{Tervalent Riemannian manifolds}
Let $(M,g)$ be an $n$-dimensional Riemannian manifold. A
\emph{tervalent Riemannian structure} is a totally symmetric
$(0,3)$-tensor field $C$, called the \emph{skewness tensor} or
\emph{cubic form}. Lauritzen called such a triplet $(M,g,C)$ a
statistical manifold.

On $(M,g,C)$, define the $(1,2)$-tensor field $K$ by
$C(X,Y,Z)=g(K(X)Y,Z)$. The associated connection and its conjugate
connection are, respectively,
\[
\nabla=\nabla^g-\frac12K,
\qquad
\nabla^*=\nabla^g+\frac12K,
\]
where $\nabla^g$ is the Levi-Civita connection of $g$.
Conversely, a statistical structure $(M,g,\nabla)$ determines the
symmetric cubic form $C=\nabla g$. Thus the two formulations are
equivalent.

The curvature tensor $R$ of $\nabla$ is related to $R^g$ by
\begin{equation}
R(X,Y)Z=R^g(X,Y)Z-\frac12D(X,Y)Z
+\frac14[K(X),K(Y)]Z,\label{eq:R_relation}
\end{equation}
where
\[
D(X,Y)Z=(\nabla^g_XK)(Y)Z-(\nabla^g_YK)(X)Z.
\]
The conjugate curvature satisfies
\begin{equation}
R(X,Y)Z-R^*(X,Y)Z=-D(X,Y)Z.\label{eq:R_diff}
\end{equation}
In particular, conjugate symmetry is equivalent to the Codazzi
condition for $K$, or equivalently for $C$:
\[
(\nabla^g_XC)(Y,Z,U)=(\nabla^g_YC)(X,Z,U).
\]

\subsection{Tervalent submanifolds}
Let $(M,g,C)$ be a tervalent Riemannian manifold and let
$f:N\to M$ be an immersion. The pullbacks $f^*g$ and $f^*C$
define a tervalent Riemannian structure on $N$.
If $N$ is equipped with a metric $h$ and a symmetric cubic form
$C^N$, denote by $K^N$ the corresponding skewness operator, defined by
\[
h(K^N(X)Y,Z)=C^N(X,Y,Z).
\]
The associated connection on $N$ is
\begin{equation}
{}^N\nabla_XY=\nabla^h_XY-\frac12K^N(X)Y.
\end{equation}

\begin{definition}{\rm 
An isometric immersion
$f:(N,h,C^N)\to(M,g,C)$ is called an
\emph{induced tervalent immersion} if
\[
h=f^*g,\qquad C^N=f^*C.
\]
}
\end{definition}

\begin{proposition}
An isometric immersion is an induced tervalent immersion if and
only if it is a statistical immersion with respect to the associated
statistical structures.
Moreover, for every induced tervalent immersion,
\[
f_*(K^N(X)Y)=\bigl(K(f_*X)f_*Y\bigr)^\top.
\]
\end{proposition}

\begin{proof}
The cubic form of the connection induced on $N$ by the ambient
statistical structure is
\[
(\overline{\nabla}_Xh)(Y,Z)
=C(f_*X,f_*Y,f_*Z).
\]
Thus it is precisely $f^*C$. Since the statistical connection is
uniquely determined by its metric and cubic form, the first assertion
follows. The second follows from the defining identity for $K^N$
and the orthogonal decomposition of $K(f_*X)f_*Y$ into tangential
and normal components.
\end{proof}

Let $\mathrm{I\!I}$ and $\mathrm{I\!I}^*$ denote the second fundamental
forms with respect to $\nabla$ and $\nabla^*$, and let
$\mathrm{I\!I}^{g,h}$ be the metrical second fundamental form.
For an induced tervalent immersion, the Gauss formulas give
\begin{align}
\mathrm{I\!I}(X,Y)
&=\mathrm{I\!I}^{g,h}(X,Y)
-\frac12\bigl(K(f_*X)f_*Y\bigr)^\perp,
\label{eq:tervalent-II}\\
\mathrm{I\!I}^*(X,Y)
&=\mathrm{I\!I}^{g,h}(X,Y)
+\frac12\bigl(K(f_*X)f_*Y\bigr)^\perp.
\label{eq:tervalent-IIstar}
\end{align}
Consequently,
\[
\mathrm{I\!I}+\mathrm{I\!I}^*=2\mathrm{I\!I}^{g,h}.
\]
In general, the normal component of $K(f_*X)f_*Y$ need not vanish.
Thus the two statistical second fundamental forms need not coincide,
even though the metric and cubic form are induced from the ambient
tervalent structure.

\begin{definition}{\rm 
An induced tervalent immersion is called an
\emph{adapted tervalent immersion} if
\[
K(f_*X)f_*Y\in f_*(TN)
\]
for all $X,Y\in\varGamma(TN)$.
}
\end{definition}

\begin{proposition}
An induced tervalent immersion is adapted if and only if
\[
\bigl(K(f_*X)f_*Y\bigr)^\perp=0
\]
for all $X,Y\in\varGamma(TN)$. In this case,
\[
\mathrm{I\!I}=\mathrm{I\!I}^*=\mathrm{I\!I}^{g,h}.
\]
\end{proposition}

\begin{proof}
The first assertion is the orthogonal decomposition of
$K(f_*X)f_*Y$. The second follows from
\eqref{eq:tervalent-II} and \eqref{eq:tervalent-IIstar}.
\end{proof}

\begin{corollary}
For an adapted tervalent immersion, the following conditions are
equivalent:
\begin{itemize}
\item $f$ is totally geodesic with respect to
$({}^N\nabla,\nabla)$;
\item $f$ is totally geodesic with respect to
$({}^N\nabla^*,\nabla^*)$;
\item $f:(N,h)\to(M,g)$ is a classical totally geodesic
isometric immersion;
\item $f$ is doubly totally geodesic.
\end{itemize}
\end{corollary}

\begin{proof}
For an adapted tervalent immersion, the three second fundamental
forms $\mathrm{I\!I}$, $\mathrm{I\!I}^*$, and $\mathrm{I\!I}^{g,h}$
coincide. The equivalence follows.
\end{proof}

\begin{remark}
For a general induced tervalent immersion, the condition
$C^N=f^*C$ does not imply that $\mathrm{I\!I}$ and
$\mathrm{I\!I}^*$ coincide. Nevertheless,
$\mathrm{I\!I}+\mathrm{I\!I}^*=2\mathrm{I\!I}^{g,h}$ shows that
doubly totally geodesic immersions are necessarily classically
totally geodesic. The converse holds when the normal component of
$K(f_*X)f_*Y$ vanishes, in particular for adapted tervalent
immersions. Hence the equivalence between the doubly totally
geodesic and classical totally geodesic conditions belongs to the
adapted setting, not to the general induced setting.
\end{remark}

\end{document}